\documentclass[11pt,letterpaper]{amsart}
\usepackage[T1]{fontenc}
\usepackage{lmodern,amssymb,mathtools,booktabs,array,microtype,needspace}
\usepackage[letterpaper,textwidth=6in,textheight=8.8in,centering,headsep=16pt]{geometry}
\usepackage{tikz}
\usetikzlibrary{arrows.meta,decorations.pathreplacing,calc}
\usepackage[hidelinks,pdfauthor={Tanushree Shah},
 pdftitle={Smooth and contact characterising slopes in S\textthreesuperior}]{hyperref}
\newtheorem{theorem}{Theorem}[section]
\newtheorem{lemma}[theorem]{Lemma}
\newtheorem{proposition}[theorem]{Proposition}
\newtheorem{corollary}[theorem]{Corollary}
\newtheorem*{announced}{\announcedname}
\newenvironment{announcement}[2]
  {\def\announcedname{#1~\ref{#2}}\begin{announced}}
  {\end{announced}}
\theoremstyle{definition}
\newtheorem{example}[theorem]{Example}
\newtheorem{question}[theorem]{Question}
\theoremstyle{remark}

\DeclareMathOperator{\tb}{tb}
\DeclareMathOperator{\sgn}{sgn}
\DeclareMathOperator{\PD}{PD}
\newcommand{\mtb}{\overline{\tb}}
\newcommand{\std}{\xi_{\rm std}}
\newcommand{\K}{m(5_2)}
\newcommand{\C}{\mathcal C}
\newcommand{\Z}{\mathbb Z}
\newcommand{\Q}{\mathbb Q}
\newcommand{\Surg}[2]{S^3_{#1}(#2)}
\newcommand{\lh}{\simeq_{\rm Leg}}
\newcommand{\one}{\mathbf{1}}
\newcommand{\rv}{\boldsymbol{\rho}}
\newcommand{\sig}{\sigma}
\newcommand{\arxiv}[1]{\mbox{\href{https://arxiv.org/abs/#1}{arXiv:#1}}}
\newcommand{\zig}[1]{%
 \begin{scope}[yscale=#1]
 \draw[semithick,line cap=round,line join=round]
 (-1.65,0) .. controls (-1.23,0) and (-1.01,.57) .. (-.53,.57)
 .. controls (-.22,.57) and (.002,.413) .. (.1408,.29961)
 .. controls (0.20320,0.24932) and (0.25280,0.21940) .. (0.29120,0.20036)
 .. controls (0.32960,0.18131) and (0.35680,0.17316) .. (0.37440,0.16916)
 .. controls (0.39200,0.16515) and (0.40000,0.16533) .. (0.40000,0.16533)
 .. controls (0.40000,0.16533) and (0.39200,0.16518) .. (0.37760,0.16250)
 .. controls (0.36320,0.15982) and (0.34240,0.15465) .. (0.31680,0.14618)
 .. controls (0.29120,0.13772) and (0.26080,0.12599) .. (0.22720,0.11141)
 .. controls (0.19360,0.09683) and (0.15680,0.07941) .. (0.11840,0.06037)
 .. controls (0.08000,0.04132) and (0.04000,0.02067) .. (0.00000,-0.00000)
 .. controls (-0.04000,-0.02067) and (-0.08000,-0.04132) .. (-0.11840,-0.06037)
 .. controls (-0.15680,-0.07941) and (-0.19360,-0.09683) .. (-0.22720,-0.11141)
 .. controls (-0.26080,-0.12599) and (-0.29120,-0.13772) .. (-0.31680,-0.14618)
 .. controls (-0.34240,-0.15465) and (-0.36320,-0.15982) .. (-0.37760,-0.16250)
 .. controls (-0.39200,-0.16518) and (-0.40000,-0.16533) .. (-0.40000,-0.16533)
 .. controls (-0.40000,-0.16533) and (-0.39200,-0.16515) .. (-0.37440,-0.16916)
 .. controls (-0.35680,-0.17316) and (-0.32960,-0.18131) .. (-0.29120,-0.20036)
 .. controls (-0.25280,-0.21940) and (-0.20320,-0.24932) .. (-0.14080,-0.29961)
 .. controls (-.002,-.413) and (.22,-.57) .. (.53,-.57)
 .. controls (1.01,-.57) and (1.23,0) .. (1.65,0);
 \end{scope}}
\newcommand{\frontwindow}[1]{%
 \draw[thin,densely dotted] (-2.08,-.7) -- (-2.08,#1)
 (2.08,-.7) -- (2.08,#1);}
\newcommand{\frontstart}{%
 \draw[semithick] (-2.08,0)--(-1.65,0);
 \draw[-{Stealth[length=3.4pt]},semithick] (-2.05,0)--(-1.71,0);}
\newcommand{\frontend}{\draw[semithick] (1.65,0)--(2.08,0);}
\newcommand{\frontflat}{\frontstart\draw[semithick] (-1.65,0)--(2.08,0);}
\newcommand{\twostages}[2]{%
 \frontstart
 \begin{scope}[xshift=-.825cm,xscale=.50]\zig{#1}\end{scope}
 \begin{scope}[xshift=.825cm,xscale=.50]\zig{#2}\end{scope}
 \frontend}
\numberwithin{equation}{section}
\title[Smooth and contact characterising slopes]{Smooth and contact characterising slopes}
\author{Tanushree Shah}
\date{}
\begin{document}
\begin{abstract}
We show that contact surgery can determine a Legendrian knot in the
standard tight \(3\)-sphere even when the corresponding smooth surgery
does not determine its knot type. We give a criterion for this to
happen in terms of the classical invariants of the Legendrian knot
and the Ozsv\'ath-Szab\'o \(\tau\)-invariants of the other knots
giving the same smooth surgery. We also show that if two oriented
Legendrian knots become isotopic after one positive stabilisation
and after one negative stabilisation, then they have the same
collections of contact \((c)\)-surgeries for \(c>0\) and \(c<-1\).
We start the study of geography of contact and smooth characterising slope for different kinds of points in a mountain range. Using this for the mirror of \(5_2\), we prove that the contact slope corresponding to smooth
\((-1)\)-surgery, when non-zero, is characterising precisely for the
pure stabilisations. We give further examples among twist knots, connected
sums, torus knots and their cables.
\end{abstract}

\maketitle

\section{Introduction}\label{sec:intro}
Given a knot \(K\) in \(S^3\), a rational number \(s\) is said to be a
characterising slope for \(K\) if whenever the result of \(s\)-surgery
on a knot \(J\) in \(S^3\) is orientation preserving diffeomorphic to
the result of \(s\)-surgery on \(K\), the knots \(J\) and \(K\) are
isotopic. There has been substantial progress in determining characterising
slopes in the smooth category. In this paper we study the corresponding
problem in contact topology, with particular emphasis on the interaction
between smooth and contact characterisation. We denote smooth surgery by
\(\Surg{s}{K}\).

Let \(L\) be a Legendrian knot in \((S^3,\std)\). Contact \((c)\)-surgery
on \(L\) is obtained by doing smooth \((c+\tb(L))\)-surgery and extending
the contact structure on the complement of a standard neighbourhood of
\(L\) by a tight contact structure on the surgery torus. In general there
may be more than one tight extension, and we denote by \(\C_c(L)\) the
resulting collection of contact manifolds. Following Li and
Zhang~\cite{LZ}, we say that a non-zero rational number \(c\) is a contact
characterising slope for \(L\) if whenever \(\C_c(L)\) and \(\C_c(L')\)
are contactomorphic, the knots \(L\) and \(L'\) are Legendrian isotopic.
Here equality of collections means that there is a bijection between their
entries pairing contactomorphic contact manifolds. Unless otherwise stated,
we consider Legendrian knots up to unoriented Legendrian isotopy.
All contactomorphisms preserve coorientation. We write \(\lh\) for Legendrian
isotopy. Recall that
\begin{equation}\label{eq:slope}
                         s=c+\tb(L).
\end{equation}

The basic source of contact characterising slopes is the theorem of Li and
Zhang~\cite{LZ}. If \(L\) is determined by its smooth knot type together
with its Thurston--Bennequin invariant \(\tb(L)\) and the absolute value
of its rotation number \(r(L)\), then every non-zero rational number \(c\)
for which \(c+\tb(L)\) is smoothly characterising is contact characterising
for \(L\). This leads to the following question.

\begin{question}\label{q:main}
Can a contact slope be characterising for a Legendrian knot when the
corresponding smooth slope is non-characterising for its smooth knot type?
\end{question}

We will see that the answer is yes. For example, smooth
\((-1)\)-surgery does not determine the mirror of \(5_2\), but
Legendrian surgery determines its once stabilised representative.
We first discuss the general results that give this example.

\subsection*{General results}
Suppose that \(\C_c(L_0)\cong\C_c(L_1)\). An observation from the
proof of Li and Zhang's theorem \cite{LZ} is that one can recover
the classical invariants before knowing the smooth knot type. More
precisely, we have
\[
      \tb(L_0)=\tb(L_1)\qquad\text{and}\qquad
      |r(L_0)|=|r(L_1)|.
\]
See Lemma~\ref{lem:classical}. In particular, the smooth surgery
coefficients agree. We can now use Plamenevskaya's inequality
\cite{Pl} to rule out other smooth knot types. We state the general
results with the numbers they have in Section~\ref{sec:general},
where they are proved.

\newcommand{\CriterionStatement}{%
Let \(L_0\) represent \(K_0\) in \((S^3,\std)\), let
\(c\in\Q\setminus\{0\}\) and put \(s=\tb(L_0)+c\).
Suppose there is a number \(b_0\) such that \(\tau(J)\leq b_0\)
for every knot \(J\) distinct from \(K_0\) with
\(\Surg{s}{J}\cong\Surg{s}{K_0}\). If
\[
                     \tb(L_0)+|r(L_0)|>2b_0-1 ,
\]
then every \(L_1\) with \(\C_c(L_1)\cong\C_c(L_0)\) has smooth
knot type \(K_0\) and the same classical invariants as \(L_0\), up
to orientation. In particular, if these data determine \(L_0\) up to
Legendrian isotopy, then \(c\) is contact characterising for \(L_0\).%
}
\begin{announcement}{Theorem}{prop:general}
  \CriterionStatement
\end{announcement}

Notice that we only need to know that the classical invariants
distinguish \(L_0\) from the other representatives of \(K_0\).
In particular, \(K_0\) need not be Legendrian simple. If the same
bound \(b_0\) works for all \(s\), then every non-zero rational
contact slope is characterising for such an \(L_0\) satisfying the
inequality.

What happens if there are several representatives of \(K_0\) with
the same classical invariants? Let \(S_+\) and \(S_-\) denote
positive and negative stabilisation, respectively. Etnyre \cite{E}
showed that if \(S_\epsilon^n(L_0)\lh S_\epsilon^n(L_1)\) for some
\(n\) and one sign \(\epsilon\), then contact \((+1)\)-surgery
on \(L_0\) and \(L_1\) gives contactomorphic manifolds. We extend
his argument as follows.

\newcommand{\SliceStatement}{%
Let \(L_0,L_1\) be oriented Legendrian knots in \((S^3,\std)\) with
the same Thurston--Bennequin invariant. Suppose that
\(S_\epsilon(L_0)\lh S_\epsilon(L_1)\) as oriented Legendrian knots
for each \(\epsilon\in\{+,-\}\). Then
\[
           \C_c(L_0)\cong\C_c(L_1)
              \quad\text{for \(c>0\) or \(c<-1\).}
\]%
}
\begin{announcement}{Lemma}{lem:layer}
  \SliceStatement
\end{announcement}

The reason for considering both signs is that the sign of the
stabilisation in the proof can depend on the tight extension over
the surgery solid torus. For contact \((1/k)\)-surgery we can
choose this sign.

\newcommand{\OneSignStatement}{%
Suppose \(L_0,L_1\) are oriented Legendrian knots with
\(S_\eta(L_0)\lh S_\eta(L_1)\) as oriented knots for \emph{one}
sign \(\eta\). Then
\(\C_{1/k}(L_0)\cong\C_{1/k}(L_1)\) for every integer \(k\geq1\).%
}
\begin{announcement}{Corollary}{sign}
  \OneSignStatement
\end{announcement}

Suppose now that two distinct knots give the same smooth surgery.
When do the corresponding contact surgeries agree? For smooth
\((\pm1)\)-surgery we have the following sufficient condition.

\newcommand{\HomologySphereStatement}{%
Suppose \(\Surg{s}{K_0}\cong\Surg{s}{K_1}\) with \(s=\pm1\).
Let \(L_i\) represent \(K_i\), with \(\tb(L_0)=\tb(L_1)=t\)
and \(|r(L_0)|=|r(L_1)|\). Put \(c=s-t\ne0\). If every member of
\(\C_c(L_0)\) and \(\C_c(L_1)\) is overtwisted, then
\(\C_c(L_0)\cong\C_c(L_1)\). In fact, the corresponding contact
structures are isotopic after any fixed orientation preserving
identification of the surgery manifolds.%
}
\begin{announcement}{Proposition}{prop:transfer}
  \HomologySphereStatement
\end{announcement}

For other integral surgeries the Euler classes of the contact
structures need to be compared as well. We call a stabilisation
\emph{mixed} if we have stabilised at least once with each sign,
and \emph{pure} if we have stabilised one or more times, all with
the same sign.

\newcommand{\OddSurgeryStatement}{%
Suppose \(\Surg{s}{K_0}\cong\Surg{s}{K_1}\) for an odd integer \(s\).
Let \(L_i\) be a mixed stabilisation representing \(K_i\), with
\[
      \tb(L_i)=t,\qquad r(L_i)=0,\qquad t\equiv-1\pmod{|s|}.
\]
If \(N=s-t>0\), then \(\C_N(L_0)\cong\C_N(L_1)\).
Thus \(N\) is non-characterising for both knots whenever
\(K_0\) and \(K_1\) are distinct.%
}
\begin{announcement}{Proposition}{odd}
  \OddSurgeryStatement
\end{announcement}

A particularly useful case occurs when the smooth surgery coefficient
agrees with the contact framing of each of the two knots. Although
we do not consider contact \((0)\)-surgery, we can stabilise both
knots and keep the smooth coefficient fixed.

\newcommand{\StabilisationStatement}{%
Let \(K_0,K_1\) be distinct knots with
\(\Surg{s}{K_0}\cong\Surg{s}{K_1}\), where \(s=\pm1\).
Suppose \(L_i\) represents \(K_i\), \(\tb(L_i)=s\) and
\(r(L_0)=r(L_1)\). For \(a,b\geq0\) with \(a+b>0\), we have
\[
 \C_{a+b}\bigl(S_+^a S_-^b(L_0)\bigr)
       \cong\C_{a+b}\bigl(S_+^a S_-^b(L_1)\bigr).
\]
In particular, \(a+b\) is non-characterising for both stabilisations.%
}
\begin{announcement}{Corollary}{rem:shift}
  \StabilisationStatement
\end{announcement}

In fact, after \(k\) stabilisations every contact \((c)\)-surgery
with \(0<c\leq k\) is overtwisted. We will see in
Lemmas~\ref{lem:disk} and~\ref{OT} that if we start with two
smoothly isotopic oriented Legendrian knots with the same classical
invariants and stabilise both in the same way \(k\) times, then
their surgery collections agree throughout this interval.

\subsection*{The mirror of \texorpdfstring{\(5_2\)}{5-2}}

Let \(\K\) denote the mirror of \(5_2\). Baldwin and
Sivek~\cite{BS} proved that every rational number outside
\(\Z_{<0}\) is a smooth characterising slope for \(\K\). They also
recalled a surgery description of Akbulut~\cite{Akb} which, on taking
mirrors, gives
\begin{equation}\label{eq:partner}
              \Surg{-1}{\K}\cong\Surg{-1}{P(3,-3,-8)} .
\end{equation}
In particular, \(-1\) is not a smooth characterising slope for \(\K\).
For the remaining negative integers a complete smooth classification is
not presently known. However, by \cite[Proposition~5.3]{BS}, we can take
\(b_0=0\) in Theorem~\ref{prop:general} for \emph{every} smooth slope.

We recall the Legendrian classification of \(\K\) due to Etnyre, Ng and
V\'ertesi~\cite{ENV}. There are exactly two maximal Thurston--Bennequin
representatives \(L_0,L_1\), both with \(\tb=1\) and \(r=0\).
After one stabilisation of either sign they become Legendrian isotopic.
Every non-maximal representative destabilises to one of them. Thus, for
non-negative integers \(a,b\) with \(a+b>0\), we write
\[
               L_{a,b}=S_+^a S_-^b(L_i),\qquad i=0,1 .
\]
Thus \(L_{a,b}\) is a pure stabilisation if \(ab=0\) and a mixed
stabilisation if \(ab>0\). Every non-maximal representative
is determined by its classical invariants up to unoriented Legendrian
isotopy, although \(\K\) itself is Legendrian non-simple.

For a pure stabilisation the sum \(\tb+|r|\) is \(1\), so
Theorem~\ref{prop:general} gives the following.

\newcommand{\PureStatement}{%
For every \(a\geq1\), each non-zero rational number is a
contact characterising slope for \(L_{a,0}\) and \(L_{0,a}\).%
}
\begin{announcement}{Corollary}{thm:pure}
  \PureStatement
\end{announcement}

For example, contact
\((-1)\)-surgery on \(L_{1,0}\) gives smooth \((-1)\)-surgery.
Thus, although the manifold in \eqref{eq:partner} does not determine
the smooth knot, this single contact manifold determines the Legendrian
knot. To the author's knowledge these are the first examples of contact
characterising slopes for which the corresponding smooth slopes are
non-characterising.

For the maximal representatives the same inequality rules out all
other smooth knot types. We are left with the problem of distinguishing
\(L_0\) and \(L_1\). Bourgeois, Ekholm and Eliashberg~\cite{BEE}
distinguish their Legendrian surgeries, as used in
\cite[Corollary~1.4]{LZ}. On the other hand, by
Lemma~\ref{lem:layer} their surgery collections agree for
\(c>0\) or \(c<-1\). See Theorem~\ref{thm:max}.

For mixed stabilisations we have
\[
                \tb(L_{a,b})+|r(L_{a,b})|=1-2\min\{a,b\}\leq-1.
\]
Thus the inequality used above no longer rules out the pretzel knot
in \eqref{eq:partner}. In fact, \(L_{1,1}\) and a representative
of the pretzel knot both have \(\tb=-1\) and \(r=0\). By
Corollary~\ref{rem:shift}, whenever \(a+b>2\) there is a representative
of the pretzel knot with the same contact \((a+b-2)\)-surgery
collection as \(L_{a,b}\). Li and Zhang \cite[Example~1.6]{LZ}
observed this for \(L_{4,1}\). See Theorem~\ref{thm:mixed}.

We can now say which representatives of \(\K\) are determined by
contact surgery with smooth coefficient \(-1\).

\newcommand{\FixedSlopeStatement}{%
Let \(L\) be a Legendrian representative of \(\K\).
If \(c=-1-\tb(L)\ne0\), then \(c\) is contact characterising for
\(L\) if and only if \(L\) is a pure stabilisation.%
}
\begin{announcement}{Corollary}{cor:geography}
  \FixedSlopeStatement
\end{announcement}

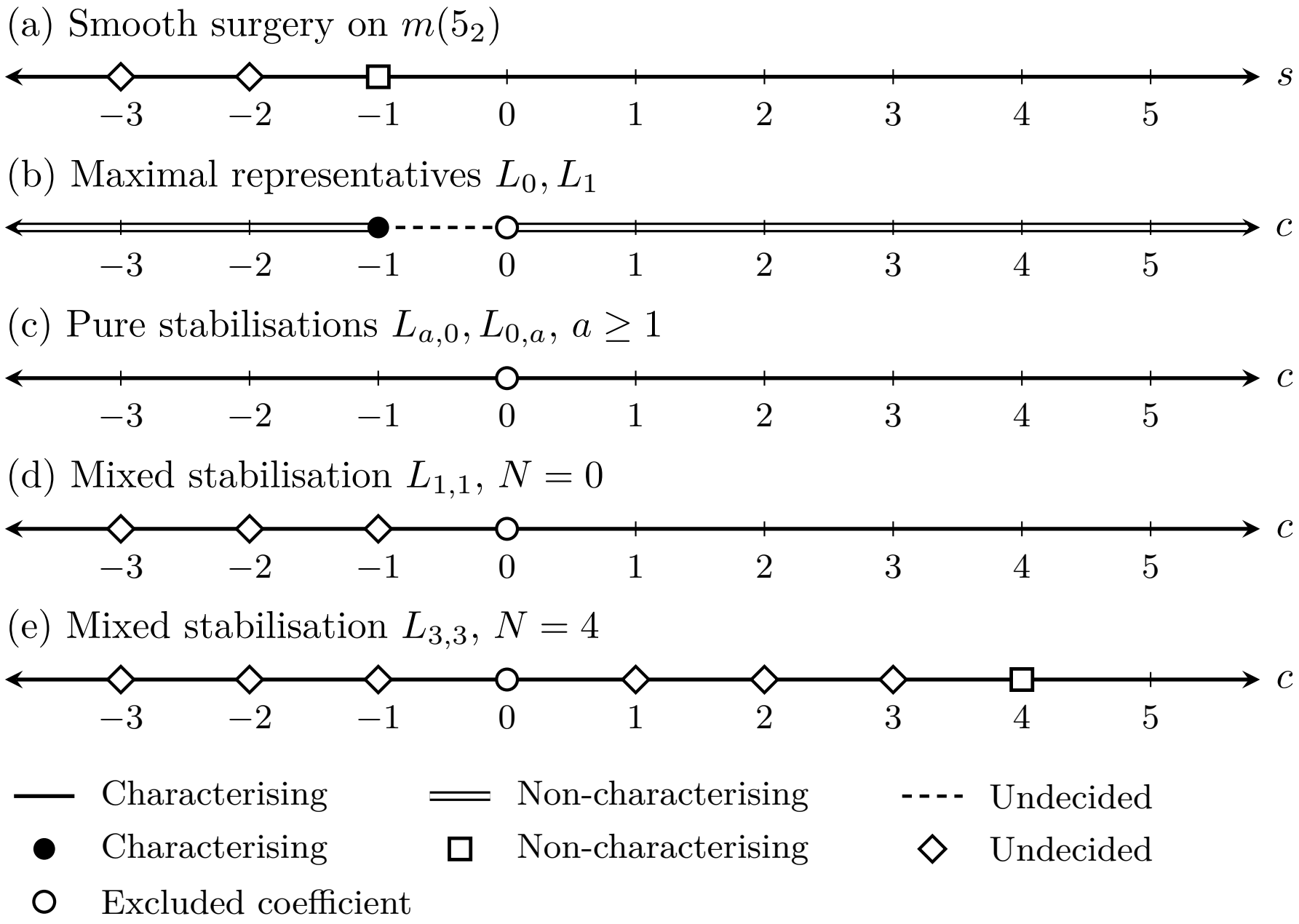
\begin{figure}[htbp]
\centering
\begin{tikzpicture}[x=1.17cm,y=1cm,font=\small,>=stealth,
  yes/.style={line width=1pt},no/.style={double=white,double distance=1.3pt,line width=.6pt},
  undecided/.style={line width=.85pt,dash pattern=on 2.5pt off 2pt}]
\newcommand{\pointopen}[1]{\draw[fill=white,line width=.8pt] (#1,0) circle (2.7pt);}
\newcommand{\pointbad}[1]{\draw[fill=white,line width=.9pt] (#1,0) ++(-2.75pt,-2.75pt) rectangle ++(5.5pt,5.5pt);}
\newcommand{\pointunknown}[1]{\draw[fill=white,line width=.8pt] (#1,0) ++(0,3.4pt) -- ++(3.4pt,-3.4pt) -- ++(-3.4pt,-3.4pt) -- ++(-3.4pt,3.4pt) -- cycle;}
\newcommand{\axislabels}{\foreach \i in {-3,-2,...,5}{\draw[thin] (\i,.068)--(\i,-.068);\node[font=\footnotesize,below=3pt] at (\i,0) {$\i$};}}
\newcommand{\rowname}[1]{\node[anchor=west,inner sep=0pt] at (-3.9,.46) {#1};}
\newcommand{\wholeaxis}[1]{\draw[yes,<->] (-3.9,0)--(5.85,0) node[right] {$#1$};\axislabels}
\begin{scope}
\rowname{(a) Smooth surgery on \(\K\)}
\wholeaxis{s}
\foreach \i in {-3,-2}{\pointunknown{\i}}\pointbad{-1}
\end{scope}
\begin{scope}[yshift=-1.37cm]
\rowname{(b) Maximal representatives \(L_0,L_1\)}
\draw[no,<-] (-3.9,0)--(-1,0);
\draw[undecided] (-1,0)--(0,0);
\draw[no,->] (0,0)--(5.85,0) node[right] {$c$};
\axislabels \fill (-1,0) circle (2.8pt); \pointopen{0}
\end{scope}
\begin{scope}[yshift=-2.74cm]
\rowname{(c) Pure stabilisations \(L_{a,0},L_{0,a}\), \(a\geq1\)}
\wholeaxis{c}\pointopen{0}
\end{scope}
\begin{scope}[yshift=-4.11cm]
\rowname{(d) Mixed stabilisation \(L_{1,1}\), \(N=0\)}
\wholeaxis{c}\foreach \i in {-3,-2,-1}{\pointunknown{\i}}\pointopen{0}
\end{scope}
\begin{scope}[yshift=-5.48cm]
\rowname{(e) Mixed stabilisation \(L_{3,3}\), \(N=4\)}
\wholeaxis{c}\foreach \i in {-3,-2,-1,1,2,3}{\pointunknown{\i}}\pointopen{0}\pointbad{4}
\end{scope}
\begin{scope}[yshift=-6.54cm,font=\footnotesize]
\draw[yes] (-3.83,0)--(-3.36,0); \node[anchor=west] at (-3.27,0) {Characterising};
\draw[no] (-.60,0)--(-.13,0); \node[anchor=west] at (-.04,0) {Non-characterising};
\draw[undecided] (3.07,0)--(3.54,0); \node[anchor=west] at (3.63,0) {Undecided};
\begin{scope}[yshift=-.48cm]
\fill (-3.595,0) circle (2.8pt); \node[anchor=west] at (-3.27,0) {Characterising};
\pointbad{-.365}\node[anchor=west] at (-.04,0) {Non-characterising};
\pointunknown{3.305}\node[anchor=west] at (3.63,0) {Undecided};
\end{scope}
\begin{scope}[yshift=-.96cm]
\pointopen{-3.595}\node[anchor=west] at (-3.27,0) {Excluded coefficient};
\end{scope}
\end{scope}
\end{tikzpicture}
\caption{Smooth and contact slopes for \(\K\). A symbol at a point
takes precedence over the line through it. In (a), (d) and (e) the
diamonds continue at every integer to the left. The last two rows
illustrate the dependence on \(N\) in Table~\ref{tab:slopes}.}
\label{fig:slopes}
\end{figure}

It is useful to compare the geography of contact characterising
slopes with that of smooth characterising slopes. In
Figure~\ref{fig:slopes} the first axis is parametrised by \(s\)
and the other four by \(c\). In the last row of
Table~\ref{tab:slopes} we set
\[
        N=a+b-2,\qquad E_N=\{j\in\Z\setminus\{0\}:j\leq N\}.
\]
These are precisely the allowed contact coefficients giving negative
integral smooth surgery on \(L_{a,b}\). In particular, \(E_0\)
consists of all negative integers. All slopes in the table and figure
are rational. By undecided we mean that the results here do not
decide the slope.

\begin{table}[htbp]
\centering\small
\setlength{\tabcolsep}{4pt}
\begin{tabular*}{\linewidth}{@{\extracolsep{\fill}}lccc@{}}
\toprule
Representative & Characterising & Non-characterising & Undecided\\
\midrule
\(L_{a,0},L_{0,a}\), \(a\geq1\) & All & None & None\\[3pt]
\(L_0,L_1\) & \(-1\) & \(c<-1\) or \(c>0\) & \(-1<c<0\)\\[3pt]
\(L_{a,b}\), \(a,b\geq1\) & \(c\notin E_N\) & \(N\) if \(N>0\) &
\(E_N\setminus\{N\}\)\\
\bottomrule
\end{tabular*}
\caption{Geography of contact slopes for \(\K\).
In each row \(c\) ranges over \(\Q\setminus\{0\}\).}\label{tab:slopes}
\end{table}

The answer can change even when both coefficients are fixed.
For every integer \(N\geq1\), \(L_{N+2,0}\) and \(L_{N+1,1}\) both
have \(\tb=-N-1\), so contact \((N)\)-surgery on either knot gives
smooth \((-1)\)-surgery on \(\K\). By Corollary~\ref{cor:geography},
\(N\) is characterising for the former and non-characterising for
the latter.

The opposite phenomenon occurs for the two maximal representatives
of \(\K\).

\newcommand{\ConverseStatement}{%
For either maximal Thurston-Bennequin representative of
\(\K\), every \(c>0\) and every non-integral \(c<-1\) is
non-characterising, although the corresponding smooth slope
\(1+c\) is characterising.%
}
\begin{announcement}{Corollary}{opposite}
  \ConverseStatement
\end{announcement}

\subsection*{Other examples}
The number of Legendrian knots with the same contact surgeries
can be arbitrarily large, even among the maximal representatives
of a prime knot. In the notation of Etnyre, Ng and V\'ertesi
\cite{ENV}, the twist knot \(K_{-2n-1}\), \(n\geq2\), has \(n\)
maximal Thurston-Bennequin representatives. They all have the same
contact \((c)\)-surgeries for \(c>0\) or \(c<-1\). For the connected
sum of \(d\) copies of this knot there are \(\binom{n+d-1}{d}\)
such representatives. As soon as \(d\geq2\), every non-integral
contact slope is characterising for each non-maximal representative.
See Corollary~\ref{composite}.

For \(K_{-2n}\), \(n\geq2\), every \(1/k\), \(k\geq1\), is
non-characterising for every maximal representative. When \(n\geq3\),
each rational number in \((0,k]\) is non-characterising for every
pure \(k\)-fold stabilisation. See Corollaries~\ref{even}
and~\ref{pure}.

For examples involving distinct smooth knot types, contact
\((+22)\)-surgery on suitable representatives of \(T_{4,5}\) and
\(T_{2,11}\) gives the same collection of contact manifolds.
Moreover, given any finite set of odd integers, there is a single
Legendrian representative of \(8_6\) for which the contact slopes
corresponding to all these smooth slopes are non-characterising.
See Example~\ref{lens} and Corollary~\ref{many}.

Finally, the phenomenon in Question~\ref{q:main} occurs for smooth
slopes of arbitrarily large denominator. For each \(n\geq9\) there
is a cable of a positive torus knot and a non-characterising smooth
slope of reduced denominator \(n\) for which the corresponding
contact slope is characterising for the maximal representative of
the cable. See Corollary~\ref{cable}.

\subsection*{Recognising the smooth knot type}
One can also ask whether a knot giving the same surgery as
\(\K\) can be recognised by looking at its Legendrian representatives.

\newcommand{\RecognitionStatement}{%
Suppose that \(\Surg{s}{J}\cong\Surg{s}{\K}\) for some rational \(s\).
Then \(J\) is isotopic to \(\K\) if and only if \(J\) admits a Legendrian
representative \(L'\) with \(\tb(L')+|r(L')|=1\).%
}
\begin{announcement}{Corollary}{cor:smooth}
  \RecognitionStatement
\end{announcement}

If representatives of \(J\) and \(\K\) have the same \(\tb\) and
\(|r|\), with \(\tb+|r|=1\), a single common member of their contact
\((c)\)-surgery collections suffices to identify \(J\) with \(\K\).
See Proposition~\ref{prop:recognise}.

We recall our conventions in Section~\ref{sec:background}, prove
the general results in Section~\ref{sec:general} and give applications
in Section~\ref{sec:applications}. We compare smooth and contact
characterisation in Section~\ref{sec:recognition}. The surgery
calculations are in Appendix~\ref{app:linear}.
\textbf{AI statement:} ChatGPT 6.2 Sol was used while writing the paper to check grammar, typos, Latex errors. Also to edit the latex equations and TikZ diagrams
\Needspace{12\baselineskip}
\section{Preliminaries}\label{sec:background}

We assume the reader is familiar with Legendrian knots and convex
surfaces as discussed in \cite{Et,H}. We recall our conventions for
surgery and the computation of the invariants of plane fields that
we will use below. We use \(K,J\) for smooth knots in \(S^3\) and
\(L\) for Legendrian knots in \((S^3,\std)\), adding subscripts as
necessary.

\subsection{Dehn surgery}
Let \(\mu\) and \(\lambda\) be the meridian and Seifert longitude of
a knot \(K\). A simple closed curve on \(\partial N(K)\) representing
the primitive class \(p\mu+q\lambda\) has slope \(p/q\). Thus the meridian has slope
\(\infty\) and the longitude has slope \(0\). We denote by
\(\Surg{p/q}{K}\) the manifold obtained by removing the interior
of \(N(K)\) and gluing in a solid torus with meridian of slope \(p/q\).
All diffeomorphisms of surgery manifolds will be orientation preserving.

We will use two simple observations about surgery. Since \(\lambda\)
is null homologous in the exterior, the meridian generates
\(H_1(\Surg{p/q}{K};\Z)\) with the single relation \(p\mu=0\).
If \(p\ne0\), the linking form evaluated on this generator is
\(q/p\) in \(\Q/\Z\), up to an overall choice of sign. Indeed, a
meridional disc of the surgery torus, together with \(q\) suitably
oriented copies of a Seifert surface for \(K\), gives a \(2\)-chain
bounding \(p\) copies of \(\mu\). A push-off of \(\mu\) into the
exterior meets each Seifert surface once.

\subsection{Standard neighbourhoods and stabilisations}
Suppose \(L\) is a Legendrian representative of \(K\). We will use
the same coordinates on the boundary of a standard neighbourhood
\(N(L)\) of \(L\). Thus \(\partial N(L)\) is a convex torus with
two dividing curves of slope \(\tb(L)\). We write
\(E(L)=S^3\setminus\operatorname{int}N(L)\).

Orient \(L\) and let \(S_+(L)\) and \(S_-(L)\) denote its positive
and negative stabilisations, respectively. Recall that
\[
 \tb(S_\pm(L))=\tb(L)-1,\qquad r(S_\pm(L))=r(L)\pm1.
\]
The two operations commute up to Legendrian isotopy, and reversing
the orientation of \(L\) interchanges them. We may take \(N(S_\pm(L))\)
to lie in the interior of \(N(L)\). The closure of the region between
the two tori is a basic slice with boundary slopes \(\tb(L)-1\) and
\(\tb(L)\). The two signs of the basic slice correspond to the two
choices of stabilisation \cite{E,H}. In particular, attaching this
slice to \(E(L)\) gives \(E(S_\pm(L))\).

Let \(\tau(K)\) denote the Ozsv\'ath--Szab\'o concordance invariant
of \(K\). Plamenevskaya \cite[Theorem~1]{Pl} showed that
\begin{equation}\label{eq:bound}
                 \tb(L)+|r(L)|\leq 2\tau(K)-1.
\end{equation}

\subsection{Contact surgery}
For contact \((c)\)-surgery on \(L\) the meridian of the solid torus
we glue to \(E(L)\) has slope \(\tb(L)+c\), while the dividing slope
on its boundary is \(\tb(L)\). We use the conventions for the Farey
graph and the description of the tight extensions in
\cite[Sections~2.1 and~2.2]{ES}. See also \cite{Gi,H}.

There is one entry in \(\C_c(L)\) for each isotopy class of tight
extensions relative to the boundary. In particular, two extensions
which give contactomorphic manifolds after gluing still contribute
two entries. For \(c=\pm1/n\), \(n\geq1\), the extension is unique.
We exclude \(c=0\), since in this case a Legendrian divide would
bound a meridional disc with twisting number zero.

\Needspace{15\baselineskip}
\subsection{The \texorpdfstring{\(d_3\)}{d3}-invariant}\label{sec:plane}
To compute the Euler class and the \(d_3\)-invariant we use the formula
of Durst and Kegel \cite[Theorem~5.1]{DK} in the form given by Etnyre,
Kegel and Onaran \cite[Lemma~4.1]{EKO}. As in \cite{EKO,ES}, we
normalise Gompf's invariant \cite{G} so that \(d_3(\std)=0\). Thus
our \(d_3\) is \(1/2\) more than the invariant in \cite{DGS,DK}.

Let \(L_1\cup\cdots\cup L_m\) be an oriented Legendrian link in
\((S^3,\std)\) and let \((Y,\xi)\) be obtained by contact
\((\epsilon_i/n_i)\)-surgery on \(L_i\), where \(\epsilon_i=\pm1\)
and \(n_i\) is a positive integer. Write \(r_i=r(L_i)\),
\(\rv=(r_1,\ldots,r_m)^T\) and \(\ell_{ij}=\operatorname{lk}(L_i,L_j)\)
for \(i\ne j\). The smooth surgery coefficient on \(L_i\) is
\(p_i/n_i\), where \(p_i=n_i\tb(L_i)+\epsilon_i\). The generalised
linking matrix of the surgery diagram is
\[
 Q=\begin{pmatrix}
     p_1           & n_2\ell_{12} & \cdots & n_m\ell_{1m}\\
     n_1\ell_{21}  & p_2          & \cdots & n_m\ell_{2m}\\
     \vdots        & \vdots       & \ddots & \vdots\\
     n_1\ell_{m1}  & n_2\ell_{m2} & \cdots & p_m
   \end{pmatrix}.
\]
Notice that if \(D=\operatorname{diag}(n_1,\ldots,n_m)\), then
\(D^{1/2}QD^{-1/2}\) is symmetric. Thus the eigenvalues of \(Q\)
are real and its signature \(\sig(Q)\) is well defined.

\begin{lemma}[Durst and Kegel]\label{lem:dk}
With the above notation we have the following.
\begin{enumerate}
\item In the contact \((\pm1)\)-surgery diagram of \cite{DG}, let
\(\mu_i\) be the common meridian class of the \(n_i\) push-offs of
\(L_i\). Then \(H_1(Y;\Z)\) is generated by the \(\mu_i\) with
relations \(Q(\mu_1,\ldots,\mu_m)^T=0\) and
\[
                 \PD(e(\xi))=\sum_{i=1}^m n_i r_i\mu_i.
\]
\item The Euler class \(e(\xi)\) is torsion if and only if
\(Qb=\rv\) has a solution \(b=(b_1,\ldots,b_m)^T\) over \(\Q\).
For any such solution we have
\[
 d_3(\xi)=\frac14\sum_{i=1}^m
       \bigl(n_i b_i r_i+(3-n_i)\epsilon_i\bigr)
        -\frac34\sig(Q).
\]
\end{enumerate}
\end{lemma}

We will use this lemma when \(n_i=1\) for all \(i\). In this case
\(Q\) is the intersection matrix of the \(4\)-manifold \(X\) obtained
by attaching \(2\)-handles to \(B^4\) along the \(L_i\) with framings
\(\tb(L_i)+\epsilon_i\). If \(\ell\) of the coefficients are \(+1\),
then \(\sum_i 2\epsilon_i=4\ell-2m\). Since \(\chi(X)=m+1\) and
\(\sigma(X)=\sig(Q)\), part~(2) gives, for \(e(\xi)\) torsion,
\begin{equation}\label{eq:d3}
 d_3(\xi)=\frac14\bigl(b^T\rv-3\sigma(X)-2(\chi(X)-1)\bigr)+\ell .
\end{equation}
In particular, when \(Q\) is nonsingular, \(b^T\rv=\rv^TQ^{-1}\rv\).

On a rational homology sphere two oriented plane fields are homotopic
if and only if they induce the same \(\operatorname{Spin}^c\) structure
and have the same \(d_3\)-invariant \cite{G}. When \(H^2(Y;\Z)\) has
odd order, the Euler class determines the \(\operatorname{Spin}^c\)
structure, since changing the latter by \(x\) changes its first Chern
class by \(2x\). Thus on an integral homology sphere we need only
compare \(d_3\). If both contact structures are overtwisted, Eliashberg's
theorem \cite{El} then gives an isotopy whenever the plane fields are
homotopic.

\section{General results on contact characterising slopes}\label{sec:general}

\subsection{Recovering the classical invariants}\label{sec:classical}
We first observe that the smooth characterising hypothesis in
\cite[Theorem~1.1]{LZ} is used to identify the smooth knot type.
The computation of the classical invariants is independent of this
step. We give the argument, making explicit the quadratic coefficient
in the sum of the \(d_3\)-invariants and treating smooth zero surgery
using the Euler class.

\begin{lemma}\label{lem:classical}
Suppose \(L_0,L_1\) are Legendrian knots in \((S^3,\std)\) and
\(c\in\Q\setminus\{0\}\). If \(\C_c(L_0)\cong\C_c(L_1)\), then
\[
       \tb(L_0)=\tb(L_1),\qquad |r(L_0)|=|r(L_1)|.
\]
\end{lemma}
\begin{proof}
Write \(c=p/q\) in lowest terms with \(q>0\). Set \(t_i=\tb(L_i)\)
and \(r_i=r(L_i)\). Comparing the first homology groups gives
\begin{equation}\label{eq:order}
                   |p+qt_0|=|p+qt_1|.
\end{equation}
If \(t_0\ne t_1\), then \(t_0+t_1=-2p/q\), so \(q=1\) or \(2\).
After interchanging the knots if necessary, the smooth coefficients
are \(D/q\) and \(-D/q\), where \(D=p+qt_0>0\).

On the meridional generators the linking forms are \(q/D\) and
\(-q/D\), up to a common sign. If \(D>1\), an isometry of the forms
gives \(u^2\equiv-1\pmod D\) for a unit \(u\). In particular
\(3\nmid D\), which also holds for \(D=1\). The computation of
Li and Zhang~\cite[Section~3.2]{LZ}, given in
Appendix~\ref{app:opposite}, shows that \(6D/q\) is a sum of two
integral squares. This is impossible since a sum of two squares
divisible by \(3\) is divisible by \(9\). Thus \(t_0=t_1=t\), say.

Suppose \(s=t+c\ne0\). As in \cite[Section~3.1]{LZ}, we sum the
\(d_3\)-invariants over the collection. This avoids having to decide
which extensions correspond under the given bijection. Orient the
push-offs in the surgery diagram of \cite{DG,DGS} compatibly with
\(L_i\). The choices of stabilisations index the tight extensions as
in \cite[Lemma~2.3 and Remark~2.4]{EKO}. For each choice the rotation
vector has the form \(r_i\one+z\), where \(\one\) is the column of
ones and \(z\) records the changes in rotation number.

Changing \(t\) by one changes each smooth framing and each pairwise
linking number by one. Thus the matrix is \(Q_t=Q_0+t\one\one^T\)
and is independent of the signs of the stabilisations. We claim that
\begin{equation}\label{eq:inverse}
                       \one^TQ_t^{-1}\one=\frac1{t+c}.
\end{equation}
Indeed, \(f(x)=\det(Q_0+x\one\one^T)\) is affine. Taking Legendrian
unknots with Thurston--Bennequin invariant \(x\) for all negative
integers \(x\) gives \(|f(x)|=|qx+p|\). Hence \(f(x)=\pm(qx+p)\)
with a fixed sign. Taking the logarithmic derivative at \(x=t\)
proves the claim.

Reversing all stabilisation signs pairs \(z\) with \(-z\).
Consequently the terms linear in \(r_i\) cancel in the sum.
Writing \(M_c\) for the number of entries, we obtain from
\eqref{eq:d3} and \eqref{eq:inverse}
\begin{equation}\label{eq:sum}
 \sum_{(Y,\xi)\in\C_c(L_i)}d_3(\xi)
             =\frac{M_c r_i^2}{4(t+c)}+F_c(t),
\end{equation}
where \(F_c(t)\) is independent of \(i\). Since the sums agree,
\(|r_0|=|r_1|\).

Finally, suppose \(s=0\) and write \(c=\pm N\), \(N\geq1\).
The second cohomology of each surgery manifold is infinite cyclic.
For \(c=N\), the coefficients of the Euler classes with respect to
a generator are \(r_i\pm(N-1)\), with one entry for \(N=1\).
See Lemma~\ref{lem:integer} and Appendix~\ref{app:integer}.
For \(c=-N\), Legendrian surgery after \(N-1\) stabilisations
\cite{DG,DGS} gives
\[
                r_i-N+1,\ r_i-N+3,\ \ldots,\ r_i+N-1 .
\]
Changing a generator changes only the sign of the coefficient.
In either case the largest absolute value is \(|r_i|+N-1\).
Comparing these values gives the result.
\end{proof}

If \(s\) is smoothly characterising, the lemma gives the criterion
of Li and Zhang. We now consider what can be said when there are
other knots giving the same smooth surgery.

\begin{theorem}\label{prop:general}
  \CriterionStatement
\end{theorem}
\begin{proof}
Let \(K_1\) be the smooth knot type of \(L_1\). By
Lemma~\ref{lem:classical} the classical invariants agree up to
orientation. Thus the two smooth coefficients agree and
\(\Surg{s}{K_1}\cong\Surg{s}{K_0}\). If \(K_1\) is distinct from
\(K_0\), then \eqref{eq:bound} gives
\[
 \tb(L_0)+|r(L_0)|=\tb(L_1)+|r(L_1)|
          \leq 2\tau(K_1)-1\leq 2b_0-1,
\]
a contradiction. The last assertion follows immediately.
\end{proof}

Notice that if the same \(b_0\) works for all smooth slopes, then
every non-zero rational contact slope is characterising for any
representative satisfying the inequality and determined within its
smooth knot type by its classical invariants.

\subsection{Surgery on knots with isotopic stabilisations}
We next extend the argument for contact \((+1)\)-surgery in
\cite{E}. Let \(V\) denote the surgery solid torus. We will find
a basic slice in \(V\) which, when attached to the exterior of the
knot, gives the exterior of a stabilisation.

\begin{lemma}\label{lem:layer}
  \SliceStatement
\end{lemma}
\begin{proof}
Subtract \(\tb(L_i)-1\) from the slopes on \(\partial N(L_i)\).
In these coordinates the dividing slope is \(1\), the dividing
slope for a stabilisation is \(0\), and the meridian of \(V\)
has slope \(u=1+c\). Fix a tight extension on \(V\) and let
\(P\) be a minimal decorated path from \(u\) clockwise to \(1\).
Recall that the first edge is undecorated.

We claim that we may represent the same extension by a path
whose last edge is a \emph{signed} edge from \(0\) to \(1\).
If \(c<-1\), then \(u<0\). The edge from \(0\) to \(\infty\)
separates the negative and positive rationals. The clockwise
interval from \(u\) to \(1\) misses \(\infty\), so \(P\) must pass
through \(0\). Since \(0\) and \(1\) are adjacent, minimality
gives the desired last edge. See Figure~\ref{fig:farey-refinement}(a).

Suppose \(c>0\). Now \(u>1\). If \(P\) passes through \(0\) we
are done. Otherwise no vertex can lie strictly between \(0\) and
\(1\), since edges in the Farey tessellation do not cross the edge
\((0,1)\). The vertex preceding \(1\) is therefore \(\infty\) or
\(v_k=1+1/k\) for some \(k\geq1\). Replace the last edge by the
appropriate one of the following paths
\[
   \infty,\ 0,\ 1
   \qquad\text{or}\qquad
   v_k,\ v_{k-1},\ \ldots,\ v_1=2,\ \infty,\ 0,\ 1 .
\]
If the original edge has a sign, give all the new edges that sign.
If it is undecorated, leave the first new edge undecorated and
give all the remaining edges the same sign, which we may choose.
See Figure~\ref{fig:farey-refinement}(b) and (c).

\begin{figure}[htbp]
\centering
\begin{tikzpicture}[font=\small,line cap=round,line join=round,
  fareyedge/.style={thin}, pathEdge/.style={line width=1.35pt}, oldedge/.style={densely dashed,line width=.65pt},
  sign/.style={inner sep=.6pt,font=\small}]
\begin{scope}[xshift=0.00cm]
\draw[thin] (0,0) circle (1.45cm);
\draw[fareyedge] (0.0000,1.4500) -- (0.0000,-1.4500);
\draw[fareyedge] (1.4500,0.0000) arc[start angle=90.0000,delta angle=90.0000,radius=1.4500cm];
\draw[fareyedge] (0.0000,-1.4500) arc[start angle=0.0000,delta angle=90.0000,radius=1.4500cm];
\draw[fareyedge] (0.0000,-1.4500) arc[start angle=0.0000,delta angle=135.0000,radius=0.6006cm];
\draw[fareyedge] (-1.4500,0.0000) arc[start angle=90.0000,delta angle=-135.0000,radius=0.6006cm];
\draw[fareyedge] (-1.0253,-1.0253) arc[start angle=-45.0000,delta angle=157.5000,radius=0.2884cm];
\draw[pathEdge] (-1.3396,-0.5549) arc[start angle=-67.5000,delta angle=157.5000,radius=0.2884cm];
\draw[pathEdge] (-1.4500,0.0000) arc[start angle=-90.0000,delta angle=90.0000,radius=1.4500cm];
\node[sign] at (-0.2550,0.2550) {$\delta$};
\draw[pathEdge] (0.0000,1.4500) arc[start angle=180.0000,delta angle=90.0000,radius=1.4500cm];
\node[sign] at (0.2550,0.2550) {$\epsilon$};
\fill (0.0000,1.4500) circle (1.25pt);
\node[inner sep=0pt] at (0.0000,1.7000) {$0$};
\fill (1.4500,0.0000) circle (1.25pt);
\node[inner sep=0pt] at (1.7000,0.0000) {$1$};
\fill (0.0000,-1.4500) circle (1.25pt);
\node[inner sep=0pt] at (0.0000,-1.7000) {$\infty$};
\fill (-1.4500,0.0000) circle (1.25pt);
\node[inner sep=0pt] at (-1.7600,0.0000) {$-1$};
\fill (-1.0253,-1.0253) circle (1.25pt);
\node[inner sep=0pt] at (-1.2021,-1.2021) {$-2$};
\fill (-1.3396,-0.5549) circle (1.25pt);
\node[inner sep=0pt] at (-1.6537,-0.6850) {$-\frac32$};
\node[font=\small] at (0,-2.02) {(a) \(u=-3/2\)};
\end{scope}
\begin{scope}[xshift=4.65cm]
\draw[thin] (0,0) circle (1.45cm);
\draw[fareyedge] (0.0000,1.4500) arc[start angle=0.0000,delta angle=-90.0000,radius=1.4500cm];
\draw[fareyedge] (1.4500,0.0000) arc[start angle=90.0000,delta angle=135.0000,radius=0.6006cm];
\draw[fareyedge] (0.0000,-1.4500) arc[start angle=0.0000,delta angle=90.0000,radius=1.4500cm];
\draw[fareyedge] (0.0000,-1.4500) arc[start angle=180.0000,delta angle=-135.0000,radius=0.6006cm];
\draw[fareyedge] (1.0253,-1.0253) arc[start angle=45.0000,delta angle=157.5000,radius=0.2884cm];
\draw[oldedge] (0.0000,-1.4500) arc[start angle=-180.0000,delta angle=-90.0000,radius=1.4500cm];
\draw[pathEdge] (0.5549,-1.3396) arc[start angle=22.5000,delta angle=157.5000,radius=0.2884cm];
\draw[pathEdge] (0.0000,-1.4500) -- (0.0000,1.4500);
\node[sign] at (-0.2000,0.0200) {$\epsilon$};
\draw[pathEdge] (0.0000,1.4500) arc[start angle=180.0000,delta angle=90.0000,radius=1.4500cm];
\node[sign] at (0.2550,0.2550) {$\epsilon$};
\fill (0.0000,1.4500) circle (1.25pt);
\node[inner sep=0pt] at (0.0000,1.7000) {$0$};
\fill (1.4500,0.0000) circle (1.25pt);
\node[inner sep=0pt] at (1.7000,0.0000) {$1$};
\fill (0.0000,-1.4500) circle (1.25pt);
\node[inner sep=0pt] at (0.0000,-1.7000) {$\infty$};
\fill (-1.4500,0.0000) circle (1.25pt);
\node[inner sep=0pt] at (-1.7600,0.0000) {$-1$};
\fill (1.0253,-1.0253) circle (1.25pt);
\node[inner sep=0pt] at (1.2021,-1.2021) {$2$};
\fill (0.5549,-1.3396) circle (1.25pt);
\node[inner sep=0pt] at (0.6506,-1.5706) {$3$};
\node[font=\small] at (0,-2.02) {(b) \(u=3\)};
\end{scope}
\begin{scope}[xshift=9.30cm]
\draw[thin] (0,0) circle (1.45cm);
\draw[fareyedge] (0.0000,1.4500) arc[start angle=0.0000,delta angle=-90.0000,radius=1.4500cm];
\draw[fareyedge] (1.4500,0.0000) arc[start angle=90.0000,delta angle=90.0000,radius=1.4500cm];
\draw[fareyedge] (1.4500,0.0000) arc[start angle=90.0000,delta angle=135.0000,radius=0.6006cm];
\draw[fareyedge] (0.0000,-1.4500) arc[start angle=0.0000,delta angle=90.0000,radius=1.4500cm];
\draw[oldedge] (1.3396,-0.5549) arc[start angle=-112.5000,delta angle=-157.5000,radius=0.2884cm];
\draw[pathEdge] (1.3396,-0.5549) arc[start angle=67.5000,delta angle=157.5000,radius=0.2884cm];
\draw[pathEdge] (1.0253,-1.0253) arc[start angle=45.0000,delta angle=135.0000,radius=0.6006cm];
\node[sign] at (0.5200,-1.1200) {$\epsilon$};
\draw[pathEdge] (0.0000,-1.4500) -- (0.0000,1.4500);
\node[sign] at (-0.2000,0.0200) {$\epsilon$};
\draw[pathEdge] (0.0000,1.4500) arc[start angle=180.0000,delta angle=90.0000,radius=1.4500cm];
\node[sign] at (0.2550,0.2550) {$\epsilon$};
\fill (0.0000,1.4500) circle (1.25pt);
\node[inner sep=0pt] at (0.0000,1.7000) {$0$};
\fill (1.4500,0.0000) circle (1.25pt);
\node[inner sep=0pt] at (1.7000,0.0000) {$1$};
\fill (0.0000,-1.4500) circle (1.25pt);
\node[inner sep=0pt] at (0.0000,-1.7000) {$\infty$};
\fill (-1.4500,0.0000) circle (1.25pt);
\node[inner sep=0pt] at (-1.7600,0.0000) {$-1$};
\fill (1.0253,-1.0253) circle (1.25pt);
\node[inner sep=0pt] at (1.2021,-1.2021) {$2$};
\fill (1.3396,-0.5549) circle (1.25pt);
\node[inner sep=0pt] at (1.6537,-0.6850) {$\frac32$};
\node[font=\small] at (0,-2.02) {(c) \(u=3/2\)};
\end{scope}
\end{tikzpicture}
\caption{Decorated paths in the proof of Lemma~\ref{lem:layer}.
Bold edges give the path ending in \((0,1)\), with the first edge undecorated.
In (a) the path is minimal. In (b) the dashed edge originally has sign \(\epsilon\).
In (c) the dashed edge is undecorated. The new signed edges all have sign \(\epsilon\).
Only the relevant Farey edges are shown.}\label{fig:farey-refinement}
\end{figure}
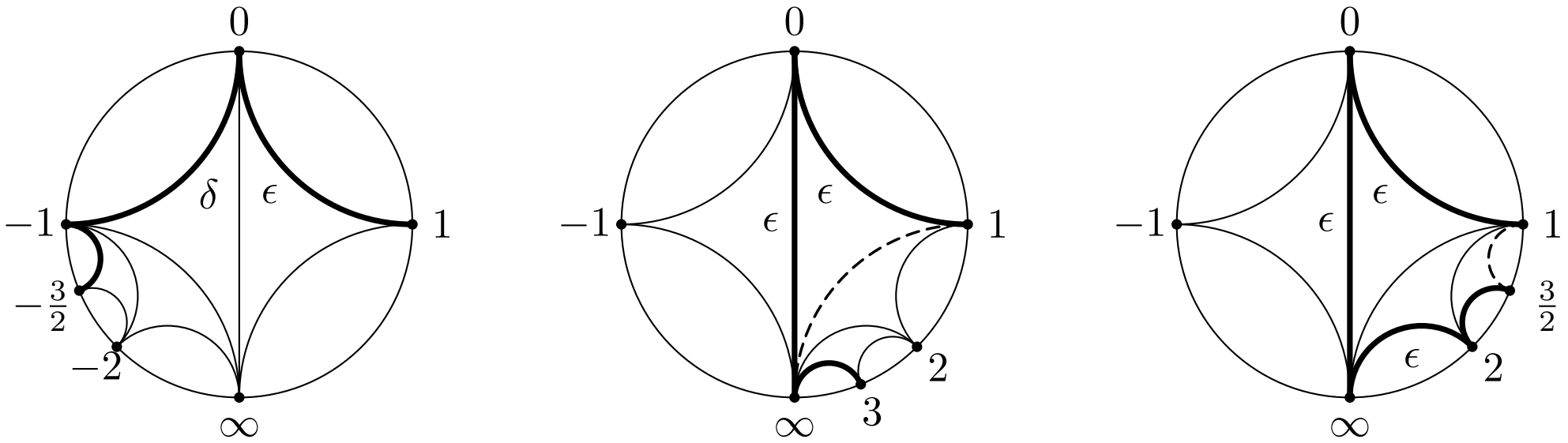

Shorten first across the triangle with vertices \(\infty,0,1\).
In the second case shorten next across \(2,\infty,1\), and then
successively across \(v_j,v_{j-1},1\) for \(2\leq j\leq k\).
At each step the two signs agree or the first edge is undecorated.
Thus we recover \(P\) with its original decoration. By the gluing
rule in \cite[Section~2.1]{ES} the refined path gives the same
contact structure on \(V\). This proves the claim.

\Needspace{9\baselineskip}
Let \(\epsilon\) be the sign of the last edge. Splitting off the
corresponding basic slice gives \(V=V'\cup B_\epsilon(0,1)\).
For a sign \(\eta\) determined by \(\epsilon\), this is precisely
the slice between \(N(L_i)\) and \(N(S_\eta(L_i))\)
\cite{H,E}. Hence
\[
 E(L_i)\cup V
    =\bigl(E(L_i)\cup B_\epsilon(0,1)\bigr)\cup V'
    \cong E(S_\eta(L_i))\cup V'.
\]
The oriented Legendrian isotopy of the
two stabilisations identifies the exteriors with their meridians and
longitudes. Gluing the same marked \(V'\) therefore gives
contactomorphic manifolds. Since the choice of extension on \(V\)
was arbitrary, this identifies the two collections with multiplicity.
\end{proof}

In the last description the contact coefficient is \(c+1\), since
stabilising decreases the Thurston--Bennequin invariant by one.
For each extension we have identified a particular surgery on a
stabilisation. This does not require that every extension for the
stabilisation occur. If \(c=-1\), the only edge is the undecorated
edge \((0,1)\). If \(-1<c<0\), the clockwise interval from \(u\)
to \(1\) misses \(0\). These are exactly the cases where the above
argument does not give a signed final edge \((0,1)\).

\begin{corollary}\label{sign}
  \OneSignStatement
\end{corollary}
\begin{proof}
Here \(u=v_k\) is adjacent to \(1\), so there is a single
undecorated edge. In the refinement of
Figure~\ref{fig:farey-refinement}(c) we can choose the sign giving
the specified stabilisation. The argument of Lemma~\ref{lem:layer}
now applies.
\end{proof}

\subsection{Integral contact surgery}
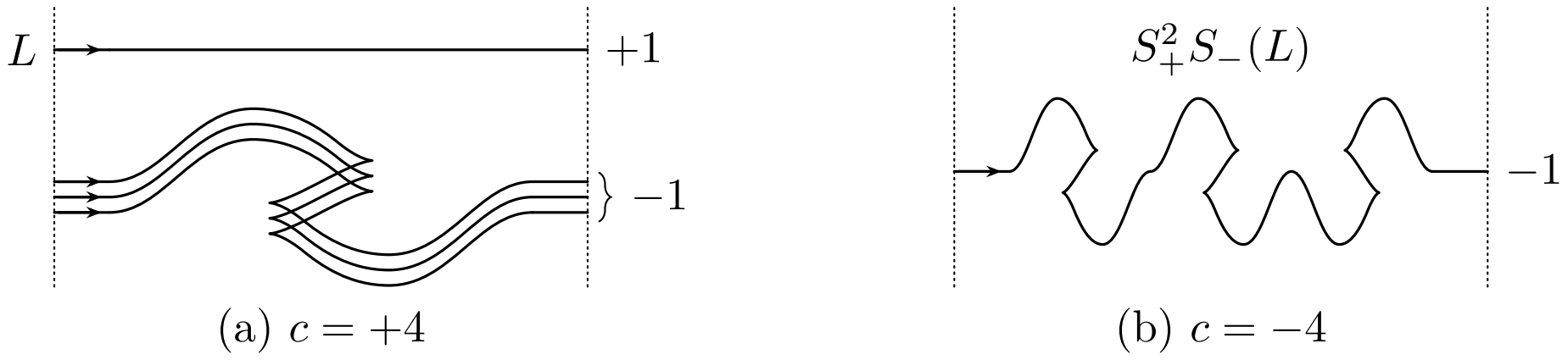
\begin{figure}[htbp]
\centering
\begin{tikzpicture}[font=\small,line cap=round]
\begin{scope}[xshift=-3.62cm]
  \frontwindow{1.48}
  \begin{scope}[yshift=1.15cm]\frontflat\end{scope}
  \node[left] at (-2.08,1.15) {\(L\)};
  \node[right] at (2.08,1.15) {\(+1\)};
  \foreach \z in {-.12,0,.12}{
    \begin{scope}[yshift=\z cm]\frontstart\zig{1}\frontend\end{scope}}
  \draw[decorate,decoration={brace,amplitude=2.6pt}] (2.17,.19)--(2.17,-.19);
  \node[right] at (2.28,0) {\(-1\)};
  \node at (0,-1.04) {(a) \(c=+4\)};
\end{scope}
\begin{scope}[xshift=3.40cm]
 \frontwindow{1.48}
 \node at (0,1.15) {\(S_+^2S_-(L)\)};
 \begin{scope}[yshift=.20cm]
 \frontstart
 \foreach \x/\e in {-1.10/1,0/1,1.10/-1}{
  \begin{scope}[xshift=\x cm,xscale=.333333]\zig{\e}\end{scope}}
 \frontend
 \node[right] at (2.08,0) {\(-1\)};
 \end{scope}
 \node at (0,-1.04) {(b) \(c=-4\)};
\end{scope}
\end{tikzpicture}
\caption{Local fronts for integral contact surgery. Outside the
indicated intervals the strands follow \(L\) and its contact push-offs.
In (a) each of the three parallel copies has coefficient \(-1\).
For \(+N\) take \(N-1\) copies, all with the same zigzag. In (b)
one push-off carries the \(N-1\) stabilisations for \(-N\).
The signs shown give one of the possible choices.}\label{fig:integrals}
\end{figure}

For a positive integer \(N\) the diagram of Ding and Geiges
\cite{DG,DGS} for contact \((N)\)-surgery consists of a contact
\((+1)\)-surgery on \(L\) and, if \(N>1\), Legendrian surgery on
\(N-1\) parallel copies of a once stabilised push-off. We denote
the sign of this stabilisation by \(\epsilon\). See
Figure~\ref{fig:integrals}.

\begin{lemma}\label{lem:integer}
Let \(t=\tb(L)\), \(r_0=r(L)\), \(N\geq1\) and \(s=t+N\).
For \(N\geq2\), let \(\xi_\epsilon\) be the contact structure
obtained by contact \((N)\)-surgery with the above choice
\(\epsilon\in\{1,-1\}\). If \(s\ne0\), then
\begin{equation}\label{eq:integer}
 d_3(\xi_\epsilon)=
 \begin{cases}
  \dfrac{(r_0-\epsilon(N-1))^2}{4s}-\dfrac14 &\text{if \(s>0\)},\\[6pt]
  \dfrac{(r_0-\epsilon(N-1))^2}{4s}+\dfrac54 &\text{if \(s<0\)} .
 \end{cases}
\end{equation}
The coefficient of the Euler class in a surgery generator is
\(r_0-\epsilon(N-1)\), read modulo \(|s|\) for \(s\ne0\) and in
\(\Z\) for \(s=0\). For \(N=1\) there is a single entry and the
same formulas hold.
\end{lemma}
\begin{proof}
In the basis of Appendix~\ref{app:integer} the surgery matrix and
rotation covector are
\[
 \operatorname{diag}(s,-I_{N-1}),\qquad
 (r_0-\epsilon(N-1),\epsilon,\ldots,\epsilon).
\]
Only the first coordinate survives in the cokernel, proving the
assertion about the Euler class. For \(s\ne0\), substituting into
\eqref{eq:d3} gives
\[
 4d_3(\xi_\epsilon)=
 \frac{(r_0-\epsilon(N-1))^2}{s}-3\sgn(s)+2 .
\]
When \(N=1\) the matrix is \((t+1)\) and the covector is \((r_0)\).
\end{proof}

\begin{proposition}\label{prop:transfer}
  \HomologySphereStatement
\end{proposition}
\begin{proof}
Orient the knots so that \(r(L_0)=r(L_1)\). When \(c>0\),
match the signs in Figure~\ref{fig:integrals}(a).
Lemma~\ref{lem:integer} gives equal \(d_3\)-invariants for the
corresponding entries. When \(c<0\), use Legendrian surgery after
\(-c-1\) stabilisations \cite{DG,DGS}. Match the number of positive
stabilisations on the two push-offs as in
Figure~\ref{fig:integrals}(b). The smooth framings and rotation
numbers agree, so again the \(d_3\)-invariants agree.
The surgery manifolds are integral homology spheres. The assertion
follows from \cite{El,G}.
\end{proof}

For other integral slopes the Euler classes must also be compared.
The following case will be useful.

\begin{proposition}\label{odd}
  \OddSurgeryStatement
\end{proposition}
\begin{proof}
By \cite[Theorem~3.3]{EKO} all these contact structures are
overtwisted. Since \(s\) divides \(N-1\), Lemma~\ref{lem:integer}
gives zero Euler class for every entry. As \(H^2\) has odd order,
under any orientation preserving identification of the manifolds
the induced \(\operatorname{Spin}^c\) structures agree. By
\eqref{eq:integer} the \(d_3\)-invariants agree as well.
The result follows from \cite{G,El}.
\end{proof}

\subsection{Positive surgery on stabilisations}
We will use the following observation about the neighbourhood of a
stabilisation. For the integral case see also
\cite[Theorems~3.3 and~3.4]{EKO}.

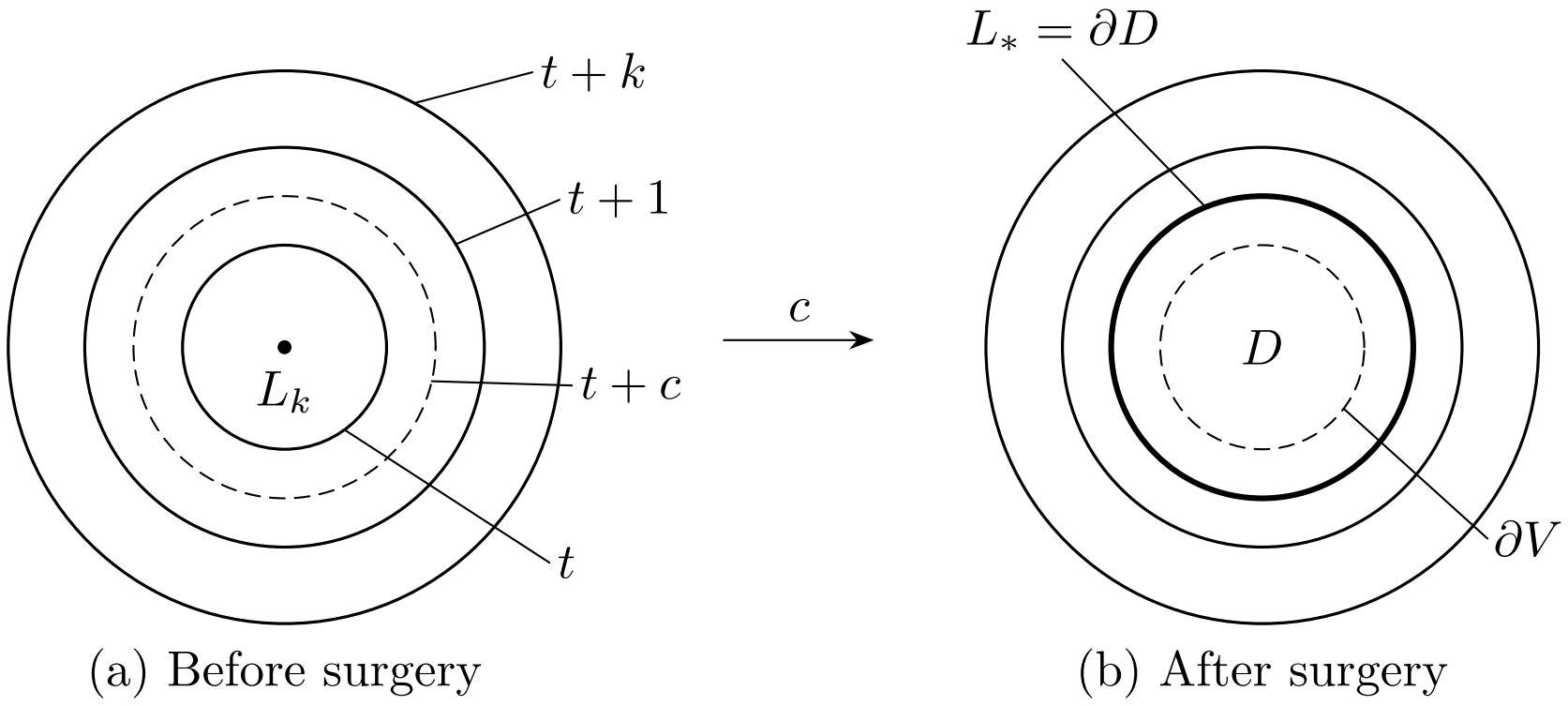
\begin{figure}[htbp]
\centering
\begin{tikzpicture}[font=\small,line cap=round,line join=round]
\begin{scope}[xshift=-3.34cm]
\foreach \rad in {.72,1.41,1.95}{\draw[semithick] (0,0) circle(\rad);}
\draw[densely dashed] (0,0) circle(1.066);
\fill (0,0) circle(1.4pt);
\node[below=1pt] at (0,0) {\(L_k\)};
\foreach \ang/\rad/\x/\yy/\lab in {62/1.95/1.75/1.94/{t+k},31/1.41/1.94/1.04/{t+1},-13/1.066/2.03/-.27/{t+c},-54/.72/1.87/-1.52/{t}} {
 \draw[thin] (\ang:\rad)--(\x,\yy) node[right,inner sep=1.4pt,fill=white] {\(\lab\)}; }
\node at (0,-2.30) {(a) Before surgery};
\end{scope}
\draw[-{Stealth[length=5pt]}] (-.24,.05)--(.82,.05) node[midway,above] {\(c\)};
\begin{scope}[xshift=3.56cm]
\draw[semithick] (0,0) circle(1.95);
\draw[semithick] (0,0) circle(1.41);
\draw[densely dashed] (0,0) circle(.72);
\draw[line width=1.15pt] (0,0) circle(1.066);
\draw[thin] (112:1.066)--(-1.41,2.03) node[above,inner sep=1.3pt] {\(L_*=\partial D\)};
\node at (0,0) {\(D\)};
\draw[thin] (-37:.72)--(1.59,-1.35) node[right,inner sep=1pt] {\(\partial V\)};
\node at (0,-2.30) {(b) After surgery};
\end{scope}
\end{tikzpicture}
\caption{The disc in Lemma~\ref{lem:disk}, illustrated for \(k=2\)
and \(0<c<1\). On the left the circles represent nested tori and the
labels are dividing slopes. On the right we take a meridional section
of the filled solid torus. The heavy circle is a Legendrian divide on
the torus of slope \(t+c\).}\label{fig:divide}
\end{figure}

\begin{lemma}\label{lem:disk}
Suppose \(L_k\) is obtained from \(L_0\) by \(k\geq1\) stabilisations,
of either sign. For every rational \(c\) with \(0<c\leq k\), all the
contact \((c)\)-surgeries on \(L_k\) are overtwisted.
\end{lemma}
\begin{proof}
Let \(L_j\) be the knot after \(j\) stabilisations and take nested
standard neighbourhoods \(N(L_k)\subset\cdots\subset N(L_0)\).
Put \(t=\tb(L_k)\). Moving out from \(N(L_k)\), we see basic
slices with successive boundary slopes \(t,t+1,\ldots,t+k\).
If \(c\) is an integer, \(\partial N(L_{k-c})\) has dividing
slope \(t+c\). Otherwise the basic slice with boundary slopes
\(t+\lfloor c\rfloor\) and \(t+\lceil c\rceil\) contains a convex
torus of dividing slope \(t+c\) by \cite{H}. Call this torus \(T\).

After surgery the solid torus bounded by \(T\) has meridional slope
\(t+c\). Put \(T\) in standard form. A Legendrian divide \(L_*\)
on \(T\) bounds a meridional disc \(D\) in this solid torus. See
Figure~\ref{fig:divide}. The contact framing of \(L_*\) agrees with
the torus framing, which in turn agrees with the disc framing. Thus
\(\tb(L_*,D)=0\), contradicting the Bennequin inequality in a tight
contact manifold \cite[Theorem~3.1]{Et}. The choice of extension
on the surgery torus played no role.
\end{proof}

\begin{corollary}\label{rem:shift}
  \StabilisationStatement
\end{corollary}
\begin{proof}
The stabilised knots have Thurston--Bennequin invariant \(s-a-b\)
and equal rotation numbers. Apply Lemma~\ref{lem:disk} with
\(k=c=a+b\), followed by Proposition~\ref{prop:transfer}.
\end{proof}

Notice that stabilising once and increasing the contact coefficient
by one always preserves the smooth coefficient. In the corollary
overtwistedness allows us to identify the contact structures as well.

\begin{lemma}\label{OT}
Suppose \(L_0,L_1\) are smoothly isotopic as oriented knots and have
the same Thurston--Bennequin invariant and rotation number. If all
the entries of \(\C_c(L_0)\) and \(\C_c(L_1)\) are overtwisted,
then the collections agree. In particular this holds for \(0<c\leq k\)
when both knots are \(k\)-fold stabilisations.
\end{lemma}
\begin{proof}
In a ball disjoint from both knots perform a full Lutz twist on a
transverse unknot. The plane field is unchanged up to homotopy
relative to the complement of the ball, and the classical invariants
of the two knots are unchanged. The knots now miss a common
overtwisted disc. The plane bundle on \(S^3\) is trivial, so Dymara's
theorem~\cite{Dy} gives a Legendrian isotopy in the modified sphere.
Thus their surgery collections in this sphere agree.

We could equally well have performed the Lutz twist after surgery.
For each extension the plane fields before and after the twist are
homotopic and both contact structures are overtwisted. They are
therefore isotopic by \cite{El}. This identifies the original
collections, entry by entry. The last assertion follows from
Lemma~\ref{lem:disk}.
\end{proof}

\section{Applications}\label{sec:applications}
\subsection{The mirror of \texorpdfstring{\(5_2\)}{5-2}}\label{sec:m52}
In this subsection let \(K=\K\) and \(J_0=P(3,-3,-8)\). We first
record the consequence of Baldwin and Sivek's work that we need.

\begin{theorem}[Baldwin and Sivek]\label{thm:BS}
If \(J\) is distinct from \(K\) and \(\Surg{s}{J}\cong\Surg{s}{K}\)
for some \(s\in\Q\), then \(s\) is a negative integer and \(\tau(J)=0\).
\end{theorem}
\begin{proof}
Taking mirrors gives
\(\Surg{-s}{m(J)}\cong\Surg{-s}{5_2}\).
Since \(m(J)\) is distinct from \(5_2\), \cite[Theorem~1.1]{BS}
implies \(-s\) is a positive integer. Now
\cite[Proposition~5.3]{BS} gives \(\tau(m(J))=0\). Thus
\(\tau(J)=-\tau(m(J))=0\).
\end{proof}

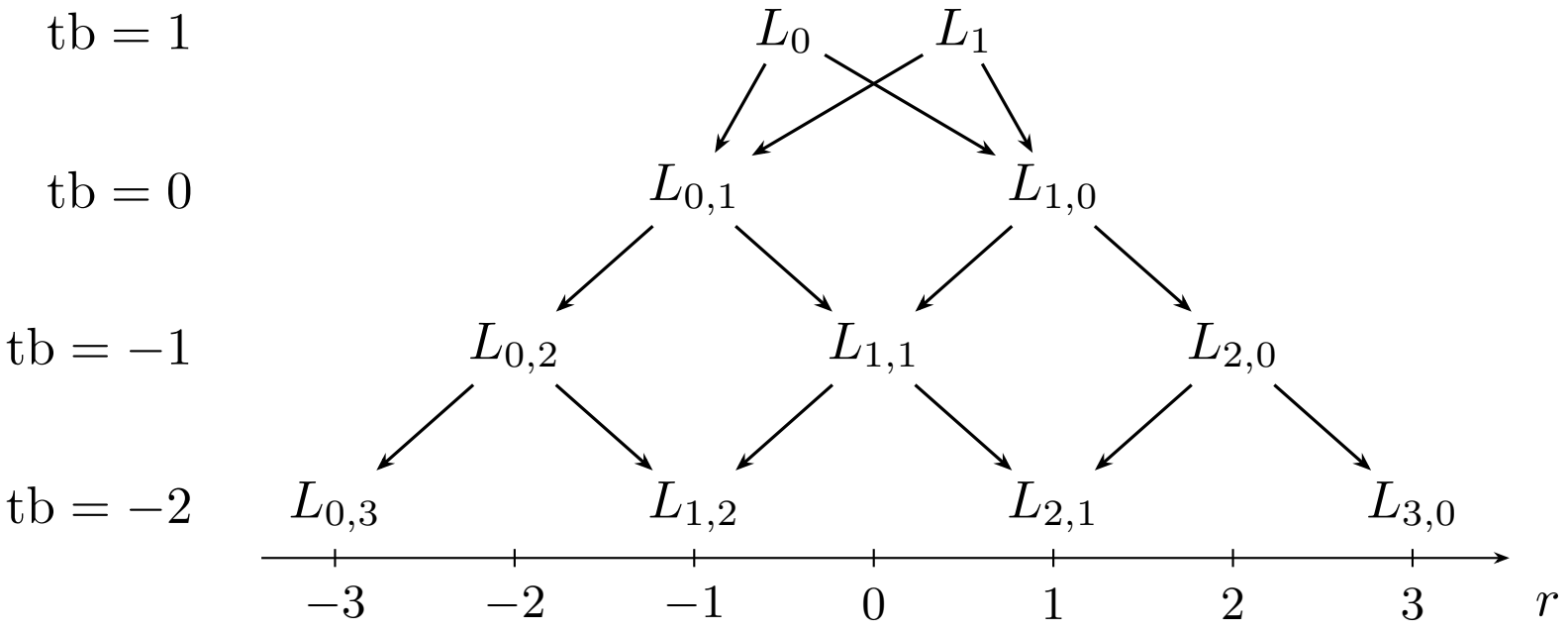
\begin{figure}[htbp]
\centering
\begin{tikzpicture}[x=1.20cm,y=1cm,font=\small,>=Stealth,kn/.style={inner sep=1.9pt,fill=white}]
\node[kn] (p) at (-.50,0) {\(L_0\)};
\node[kn] (q) at (.50,0) {\(L_1\)};
\foreach \level in {1,2,3}{
 \foreach \a in {0,...,\level}{
  \pgfmathtruncatemacro{\b}{\level-\a}
  \node[kn] (T\a\b) at (\a-\b,-1.06*\level) {\(L_{\a,\b}\)};}}
\foreach \a in {p,q}{
 \draw[-{Stealth[length=3.5pt]},semithick] (\a) -- (T01);
 \draw[-{Stealth[length=3.5pt]},semithick] (\a) -- (T10);}
\foreach \level in {1,2}{
 \foreach \a in {0,...,\level}{
  \pgfmathtruncatemacro{\b}{\level-\a}
  \pgfmathtruncatemacro{\aa}{\a+1}
  \pgfmathtruncatemacro{\bb}{\b+1}
  \draw[-{Stealth[length=3.5pt]},semithick] (T\a\b)--(T\aa\b);
  \draw[-{Stealth[length=3.5pt]},semithick] (T\a\b)--(T\a\bb);}}
\foreach \level/\value in {0/1,1/0,2/-1,3/-2}{
 \node[anchor=east] at (-3.68,-1.06*\level) {\(\tb=\value\)};}
\foreach \a in {-3,...,3}{\node[font=\footnotesize] at (\a,-3.83) {\(\a\)};}
\node[anchor=west] at (3.57,-3.83) {\(r\)};
\draw[thin,-{Stealth[length=3pt]}] (-3.41,-3.52)--(3.54,-3.52);
\foreach \a in {-3,...,3}{\draw (\a,-3.46)--(\a,-3.58);}
\end{tikzpicture}
\caption{The first three levels of stabilisations of \(\K\).
Arrows to the right and left are positive and negative stabilisations,
respectively. Both top vertices have \(r=0\) and are fixed by
orientation reversal. Below them reversal acts by reflection.}\label{fig:tree}
\end{figure}

In the notation of Etnyre, Ng and V\'ertesi~\cite{ENV}, \(K\) is the
twist knot \(K_{-4}\). Denote its two maximal Thurston--Bennequin
representatives by \(L_0,L_1\). Both have \(\tb=1\) and \(r=0\).
Their index pairs in \cite[Proposition~3.6]{ENV} are \((0,0)\)
and \((0,1)\). Reversal interchanges the two indices, and
\((1,0)\) and \((0,1)\) represent the same oriented class.
Thus each \(L_i\) is Legendrian isotopic to its reverse. Moreover,
as oriented knots,
\begin{equation}\label{eq:stabs}
       S_+(L_0)\lh S_+(L_1),\qquad S_-(L_0)\lh S_-(L_1).
\end{equation}
Every non-maximal representative destabilises to one of the two
maximal representatives \cite[Theorem~1.1]{ENV}. Thus the notation
\(L_{a,b}=S_+^aS_-^b(L_i)\) of the introduction is unambiguous for
\(a+b>0\). We have
\begin{equation}\label{eq:invariants}
             \tb(L_{a,b})=1-a-b,\qquad r(L_{a,b})=a-b .
\end{equation}
It follows that \(\tb\) and \(|r|\) determine the unordered pair
\(\{a,b\}\), and reversing orientation interchanges \(a\) and \(b\). See Figure~\ref{fig:tree}.
In particular, every non-maximal representative is determined by its
classical invariants up to unoriented Legendrian isotopy. Notice that
\begin{equation}\label{eq:sumtb}
       \tb(L_{a,b})+|r(L_{a,b})|=1-2\min\{a,b\}.
\end{equation}

\begin{corollary}\label{thm:pure}
  \PureStatement
\end{corollary}
\begin{proof}
By Theorem~\ref{thm:BS}, we may take \(b_0=0\) in
Theorem~\ref{prop:general} for every smooth slope. For a pure
stabilisation the left hand side of \eqref{eq:sumtb} is \(1\).
Since the classical invariants determine the representative in \(K\),
the result follows.
\end{proof}

\begin{theorem}\label{thm:max}
Let \(i=0,1\) and \(c\in\Q\setminus\{0\}\). If
\(\C_c(L')\cong\C_c(L_i)\) for a Legendrian knot \(L'\), then
\(L'\) is Legendrian isotopic to \(L_0\) or \(L_1\). Moreover,
\begin{enumerate}
\item \(-1\) is a contact characterising slope for \(L_i\).
\item If \(c>0\) or \(c<-1\), then
\(\C_c(L_0)\cong\C_c(L_1)\). In particular \(c\) is
non-characterising for both knots.
\end{enumerate}
\end{theorem}
\begin{proof}
Again take \(b_0=0\) in Theorem~\ref{prop:general}. Since
\(\tb(L_i)+|r(L_i)|=1\), \(L'\) represents \(K\) and has
Thurston--Bennequin invariant \(1\). There are just the two
possibilities. Their Legendrian surgeries are distinguished by
\cite[Section~7.3]{BEE}, see also \cite[Corollary~1.4(3)]{LZ}.
This gives (1). Equation~\eqref{eq:stabs} and
Lemma~\ref{lem:layer} give (2).
\end{proof}

For \(a,b>0\), \eqref{eq:sumtb} gives \(\tb(L_{a,b})+|r(L_{a,b})|\leq-1\).
To see what happens at the smooth slope \(-1\), let \(L_2\) be the
representative of \(J_0\) in \cite[Figure~1]{CL}, with the pretzel
parameter equal to \(8\). There is a Lagrangian concordance from
the maximal Thurston--Bennequin unknot to \(L_2\). By
\cite[Theorem~1.2]{Ch} such a concordance preserves both classical
invariants. Hence
\[
                  \tb(L_2)=-1,\qquad r(L_2)=0 .
\]

\begin{theorem}\label{thm:mixed}
Let \(a,b\geq1\) and put \(N=a+b-2\).
\begin{enumerate}
\item Every non-zero rational \(c\) for which \(c+1-a-b\) is not
a negative integer is contact characterising for \(L_{a,b}\).
\item If \(N>0\), then \(N\) is non-characterising for \(L_{a,b}\).
In fact,
\[
    \C_N(L_{a,b})\cong\C_N\bigl(S_+^{a-1}S_-^{b-1}(L_2)\bigr).
\]
Every contact manifold in these collections is overtwisted.
\end{enumerate}
\end{theorem}
\begin{proof}
The first assertion is \cite[Corollary~1.4(2)]{LZ}. Indeed, by
Theorem~\ref{thm:BS} the smooth slope is characterising, and
Lemma~\ref{lem:classical} determines the classical invariants.
These determine \(L_{a,b}\).

For (2) notice that \(L_{1,1}\) and \(L_2\) have the same classical
invariants \((-1,0)\), and \eqref{eq:partner} identifies their
smooth \((-1)\)-surgeries. Apply \(a-1\) positive and \(b-1\)
negative stabilisations to each. On the first knot this gives
\(L_{a,b}\). On both knots we have lowered the contact framing
by \(N\), so the contact coefficient giving smooth \((-1)\)-surgery
is now \(N\). Lemma~\ref{lem:disk}
gives overtwistedness and Corollary~\ref{rem:shift} identifies
the two collections. The underlying smooth knots are distinct.
\end{proof}

For \(N\geq2\), take \(s=-1\) and \(r(L_{a,b})=a-b\) in
\eqref{eq:integer}. The two values of \(d_3\) are
\begin{equation}\label{eq:mixed}
           \frac{5-(2a-3)^2}{4},\qquad\frac{5-(2b-3)^2}{4}.
\end{equation}
If these agree, the two extensions give isotopic overtwisted contact
structures on the closed manifold. They still contribute two entries.

\Needspace{13\baselineskip}
\subsection{The twist knots \texorpdfstring{\(K_{-2n-1}\)}{K(-2n-1)} and their connected sums}\label{sec:oddknots}
We continue to use the convention of \cite{ENV} for the smooth
twist knot \(K_m\). Set
\[
              I=\bigl((-\infty,-1)\cup(0,\infty)\bigr)\cap\Q.
\]
The two maximal representatives of \(\K\) can be replaced in the
argument above by arbitrarily many representatives of a single
prime knot type.

\begin{corollary}\label{composite}
Let \(n\geq2\), \(d\geq1\), and let \(K\) be the connected sum of
\(d\) copies of \(K_{-2n-1}\). There are
\(\binom{n+d-1}{d}\) maximal Thurston--Bennequin representatives of
\(K\), all with \((\tb,r)=(-2d-1,0)\).
\begin{enumerate}
\item At each \(c\in I\) all these representatives have the same
surgery collection. Thus every such \(c\) is non-characterising for
each maximal representative.
\item Every non-maximal representative is determined within \(K\) by
its classical invariants up to orientation. If \(d\geq2\), every
non-integral contact slope is characterising for each such representative.
\item For \(d=1\) and \(L\) non-maximal, \(c\ne0\) is characterising
whenever \(\tb(L)+c\) is smoothly characterising. For
\(K_{-5}=m(6_1)\) this holds for every contact slope of reduced
denominator at least \(35\).
\end{enumerate}
\end{corollary}
\begin{proof}
By \cite[Theorem~1.1 and Proposition~3.9]{ENV}, the \(n\) maximal
representatives \(L_1,\ldots,L_n\) of \(K_{-2n-1}\) all have
\((\tb,r)=(-3,0)\). Their graded ruling counts distinguish them even
after forgetting orientation. In particular reversal fixes each
class. For either fixed sign, a single stabilisation makes all
\(n\) knots isotopic. All other representatives destabilise.

By the connected sum theorem of Etnyre and Honda
\cite[Theorem~3.4]{EHS}, a maximal representative of \(K\) is a
sum of \(d\) of the \(L_i\). At this level there is no stabilisation
to move between summands, so the only identifications come from
permuting the summands. Counting multisets gives the stated number.
The invariants follow from additivity of \(\tb+1\) and \(r\).

Now stabilise the sum once. Put the stabilisation on the first
summand, replace this stabilised summand by any \(S_\epsilon(L_i)\),
and move the stabilisation to the second summand. For instance,
\[
 \begin{aligned}
 S_\epsilon(L_i\#L_j)
 &\lh S_\epsilon(L_{i'})\#L_j
  \lh L_{i'}\# S_\epsilon(L_j)\\
 &\lh L_{i'}\#S_\epsilon(L_{j'})
  \lh S_\epsilon(L_{i'}\#L_{j'}).
 \end{aligned}
\]
Repeating this on all summands proves (1) by Lemma~\ref{lem:layer}.

A non-maximal \(L\) is obtained by \(a\) positive and \(b\) negative
stabilisations of a maximal sum, with \(a+b>0\). By the preceding
argument only \(a,b\) matter. We recover the unordered pair from
\[
 a+b=-2d-1-\tb(L),\qquad |a-b|=|r(L)|.
\]
Reversal interchanges the two entries. By Lemma~\ref{lem:classical}
it now suffices to recognise the smooth knot. For \(d\geq2\) use
Sorya's theorem \cite[Theorem~2]{Sor} for composite knots. For
\(m(6_1)\) use Wakelin's bound for twist knots with at most three
full twists \cite[Corollary~1.3]{Wa}. Adding \(\tb(L)\) preserves
the reduced denominator.
\end{proof}

In fact, for any knot with a summand \(K_{-2n-1}\), \(n\geq2\),
each \(c\in I\) is non-characterising for every maximal representative.
Replacing \(L_i\) by \(L_j\), \(j\ne i\), changes the multiplicities
even up to reversal. One stabilisation of either sign makes the sums
isotopic.

\Needspace{13\baselineskip}
\subsection{The twist knots \texorpdfstring{\(K_{-2n}\)}{K(-2n)}}\label{sec:evenknots}
Write \(L^{(n)}_{i,j}\), \(0\leq i,j<n\), for the maximal
representatives of \(K_{-2n}\), \(n\geq2\). The indices \(i,j\)
count blocks in the front as in \cite[Proposition~3.6]{ENV}.

\begin{corollary}\label{even}
For every maximal representative of \(K_{-2n}\), \(n\geq2\), the
contact slopes \(1/k\), \(k\geq1\), are non-characterising.
If \(2i\ne n-1\) and \(2j\ne n-1\), then every \(c\in I\) is
non-characterising for \(L^{(n)}_{i,j}\). In particular the latter
conclusion holds for every maximal representative when \(n\) is even.
\end{corollary}
\begin{proof}
Write \(\bar i=n-1-i\). By \cite[Proposition~3.6]{ENV} the
oriented classes are indexed by pairs modulo
\((i,j)\sim(\bar i,\bar j)\). Reversal interchanges the indices.
Since \(L^{(n)}_{i,j}\) and \(L^{(n)}_{i',j}\) agree after one positive
stabilisation, and \(L^{(n)}_{i',j}\) and \(L^{(n)}_{i',j'}\) agree after one
negative stabilisation, Corollary~\ref{sign} gives
\[
 \C_{1/k}(L^{(n)}_{i,j})\cong\C_{1/k}(L^{(n)}_{i',j})
                         \cong\C_{1/k}(L^{(n)}_{i',j'}).
\]
The classes \(L^{(n)}_{0,0}\) and \(L^{(n)}_{0,n-1}\) are distinct even up to
reversal. This proves the first assertion.

If \((2i-n+1)(2j-n+1)\ne0\), its sign distinguishes
\(L^{(n)}_{i,j}\) from \(L^{(n)}_{\bar i,j}\), since simultaneous
reflection and interchange preserve the product. The two knots agree
after one stabilisation of either sign by \cite[Proposition~3.6]{ENV}.
Apply Lemma~\ref{lem:layer}.
\end{proof}

\begin{corollary}\label{pure}
Let \(n\geq3\). For every pure \(k\)-fold stabilisation of a maximal
representative of \(K_{-2n}\), \(k\geq1\), each rational slope in
\((0,k]\) is non-characterising. For a mixed stabilisation \(L\),
every \(c\ne0\) for which \(\tb(L)+c\) is smoothly characterising
is contact characterising.
\end{corollary}
\begin{proof}
Fix the number and sign of the stabilisations. In the pure case
there are \(\lceil n/2\rceil\) distinct oriented classes with the
same \((\tb,r)=(1-k,\pm k)\) for that sign \cite{ENV}.
Since \(r\ne0\), two distinct classes with that rotation number
remain distinct after forgetting orientation. Apply Lemma~\ref{OT}.
In the mixed case there is only one class for fixed numbers of
positive and negative stabilisations. The classical invariants
determine these numbers up to interchange, so
Lemma~\ref{lem:classical} gives the result.
\end{proof}

For \(K_{-6}=m(7_2)\) there are four unoriented maximal classes.
For example, \(L^{(3)}_{0,0}\) and \(L^{(3)}_{0,2}\) agree after
either stabilisation. All four classes have the same \(1/k\)-surgery.
In the mixed case we again use \cite[Corollary~1.3]{Wa}. The results
for \(m(6_1)\) and \(m(7_2)\) are recorded in Table~\ref{tab:twist}.

\begin{table}[htbp]
\centering\small
\renewcommand{\arraystretch}{1.38}
\begin{tabular*}{\linewidth}{@{\extracolsep{\fill}}lcc@{}}
\toprule
Representative & Non-characterising & Characterising\\
\midrule
\(m(6_1)\), maximal & \(I\) & \\
\(m(6_1)\), stabilised & & \(q\geq35\)\\
\(m(7_2)\), \(L^{(3)}_{0,0},L^{(3)}_{0,2}\) & \(I\) & \\
\(m(7_2)\), \(L^{(3)}_{0,1},L^{(3)}_{1,1}\) & \(1/j\), \(j\geq1\) &\\
\(m(7_2)\), pure \(k\)-fold & \(0<c\leq k\) & \\
\(m(7_2)\), mixed & & \(q\geq35\)\\
\bottomrule
\end{tabular*}
\caption{Some contact slopes for two twist knots. Here \(q\) is the
reduced denominator of \(c\), \(j,k\) are positive integers and
\(I=\bigl((-\infty,-1)\cup(0,\infty)\bigr)\cap\Q\). A blank
indicates that no assertion is made.}\label{tab:twist}
\end{table}

\Needspace{14\baselineskip}
\subsection{Positive torus knots}\label{sec:torus}
We first apply Proposition~\ref{odd} to a pair of torus knots with
the same lens space surgery.
\begin{example}\label{lens}
The maximal representatives of \(T_{4,5}\) and \(T_{2,11}\) have
classical invariants \((11,0)\) and \((9,0)\), respectively \cite{EH}.
Stabilise the first six times with each sign and the second five
times with each sign. Call the resulting knots \(L_0,L_1\).
Both have \((\tb,r)=(-1,0)\). By \cite[Example~1.1]{NZ},
\[
 \Surg{21}{T_{4,5}}\cong L(21,16)\cong L(21,4)
                          \cong\Surg{21}{T_{2,11}}.
\]
Thus \(+22\) is non-characterising for \(L_0,L_1\) by
Proposition~\ref{odd}. Each collection consists of two copies of
the same overtwisted contact manifold with \(e=0\) and \(d_3=5\).

On the other hand, every contact slope of reduced denominator at
least \(9\) is characterising for every representative of either
knot. Indeed the exceptional denominator in \cite[Theorem~1.1]{Mc}
would be \(\lfloor5/4\rfloor=1\) or \(\lfloor11/2\rfloor=5\).
The assertion follows from Lemma~\ref{lem:classical} and Legendrian
simplicity \cite{EH}.

\Needspace{7\baselineskip}
More generally, take \(j\geq1\) odd and set \(p=j^3+6j^2+10j+4\).
By \cite[Example~1.1]{NZ}, the two torus knots
\[
            T_{j+3,j^2+3j+1}\qquad\text{and}\qquad
            T_{j+1,j^2+5j+5}
\]
share \(p\)-surgery. Their maximal Thurston--Bennequin invariants are
positive and odd, so each has a mixed stabilisation with invariants
\((-1,0)\). Since \(p\) is odd, the contact slope \(p+1\) is
non-characterising for both of these stabilisations.
\end{example}

\Needspace{13\baselineskip}
\subsection{The knot \texorpdfstring{\(8_6\)}{8-6}}\label{sec:eightsix}
Baker and Motegi \cite[Theorem~1.5]{BM} showed that every integer
is a non-characterising slope for \(8_6\). For any finite collection
of odd integers we can use the same Legendrian representative in
all the corresponding contact surgeries.

\begin{corollary}\label{many}
For every finite set \(F\) of odd integers there is a single
Legendrian representative \(L\) of \(8_6\) for which every
\(s-\tb(L)\), \(s\in F\), is positive and non-characterising.
\end{corollary}
\begin{proof}
For each \(s\in F\) choose \(J_s\) distinct from \(8_6\) giving
the same \(s\)-surgery, as in \cite[Theorem~1.5]{BM}.
Start with a Legendrian representative of each of these knots
and of \(8_6\). Put \(t=-1-2m\prod_{s\in F}|s|\).
A representative with invariants \((x,y)\) can be stabilised to
\((t,0)\) by taking \((x-t-y)/2\) positive and \((x-t+y)/2\)
negative stabilisations. These are integers since \(x+y\) is odd.
Take \(m\) large enough that both numbers are positive for every
knot and \(t<s\) for all \(s\in F\). Apply Proposition~\ref{odd}
to each pair, using the same stabilised representative of \(8_6\)
throughout.
\end{proof}

\subsection{Cables of positive torus knots}\label{sec:cables}
Let \(C_{n,d}(J)\) denote the cable representing \(n\lambda+d\mu\)
on the boundary of a neighbourhood of \(J\). We use McCoy's
examples of torus knots and cables giving the same surgery
\cite{Mc}.

\begin{corollary}\label{cable}
For \(n\geq9\) set
\[
 w=n^2-n-1,\qquad u=n-1,\qquad v=nw+u,\qquad d=(nw-1)u .
\]
Let \(K=C_{n,d}(T_{w,u})\) and let \(L_0\) be its maximal
Thurston--Bennequin representative. The slope \(s=nd+1/n\) is
smoothly non-characterising for \(K\). If \(L=S_+^aS_-^b(L_0)\)
with \(a,b\geq0\) and \(\min\{a,b\}<n-2\), then
\[
                    c=s-\tb(L)=n^3-3n+1+\frac1n+a+b
\]
is contact characterising for \(L\).
\end{corollary}
\begin{proof}
Write \(p=n^2d+1\). Since \(wn+1=(n-1)(n^2-1)\), we have
\[
 u=\frac{wn+1}{n^2-1},\quad v=\frac{wn^3+1}{n^2-1},\quad
 d=\frac{w^2n^2-1}{n^2-1},\quad p=\frac{w^2n^4-1}{n^2-1}.
\]
Also \(w>n\), \(\lfloor v/w\rfloor=n\),
\(\gcd(w,v)=\gcd(w,u)=1\), and \(d\equiv1\pmod n\).
By \cite[Proposition~1.5]{Mc},
\begin{equation}\label{eq:cablesurgery}
 \Surg{p/n}{K}\cong\Surg{p/n^3}{T_{w,u}}
                              \cong\Surg{p/n}{T_{w,v}} .
\end{equation}
To see the first identification, write \(J=T_{w,u}\) and let
\(Y=N(J)\setminus\operatorname{int}N(K)\) be the cable space.
The filling slope has distance \(|p-n^2d|=1\) from the regular
fibre of slope \(nd\). Thus the fibration extends over the filling
to a fibration over a disc with one exceptional fibre, giving a
solid torus. A meridional disc of \(N(J)\) meets \(K\) in \(n\)
points of the same sign, so \(\mu_J=n\mu_K\) in \(H_1(Y)\).
The Seifert longitude \(\lambda_K\) winds \(n\) times around \(J\)
and has linking number zero with \(K\), so
\(\lambda_K=n\lambda_J\) in \(H_1(Y)\). Since
\[
           p\mu_J+n^3\lambda_J=n(p\mu_K+n\lambda_K)
\]
and \(\gcd(p,n)=1\), the primitive curve on the left is the
meridian of this solid torus.

The knots \(K\) and \(T_{w,v}\) are distinct since \(K\) is a
non-trivial satellite. The important point is that there is no third
knot giving this \(p/n\)-surgery. Indeed, apply
\cite[Theorem~1.1]{Mc} to \(T_{w,v}\). As \(n\geq9\), any other
knot giving this surgery is a cable of a torus knot, and
\cite[Proposition~1.5]{Mc} determines that cable uniquely.

Let \(h=wu-w-u=\mtb(T_{w,u})\). The companion is Legendrian simple
\cite{EH}, and by the contact width bound in \cite{EHC},
\[
     d/n=wu-u/n>h+1\geq\lceil\omega(T_{w,u})\rceil .
\]
Thus \cite[Theorems~1.1 and~1.6]{CEM} give Legendrian simplicity of
\(K\) and a unique maximal representative with
\[
         r(L_0)=0,\qquad \tb(L_0)=nd-|nh-d|=nh+(n-1)d .
\]
Subtracting \(wv-w-v\) gives \(2(n-2)\). It follows that
\[
 \tb(L)+|r(L)|=2g(T_{w,v})-1+2\bigl(n-2-\min\{a,b\}\bigr).
\]
Since \(\tau(T_{w,v})\leq g(T_{w,v})\), Theorem~\ref{prop:general}
applies with \(b_0=g(T_{w,v})\). Substituting for \(\tb(L)\)
gives the asserted value of \(c\).
\end{proof}

\section{Smooth and contact characterising slopes}\label{sec:recognition}

\subsection{Fixing the smooth slope}
We return to \(K=\K\), with \(L_0,L_1,L_2\) as in
Section~\ref{sec:m52}. Recall that \(L_0,L_1\) represent \(K\)
and \(L_2\) represents \(P(3,-3,-8)\). The smooth manifold in
\eqref{eq:partner} does not determine the knot on which we did
surgery. We first ask which representatives of \(K\) are determined
by their contact surgeries on this manifold.

\begin{corollary}\label{cor:geography}
  \FixedSlopeStatement
\end{corollary}
\begin{proof}
For a maximal representative \(c=-2\), so apply
Theorem~\ref{thm:max}. For \(L=L_{a,b}\) we have \(c=a+b-2\).
If \(ab=0\), apply Corollary~\ref{thm:pure}. If \(ab>0\), the
assumption \(c\ne0\) gives \(a+b>2\), so apply
Theorem~\ref{thm:mixed}.
\end{proof}

The coefficient vanishes only for \(L_{2,0}\) and \(L_{1,1}\), up
to orientation. To the author's knowledge this is the first complete
description of how contact characterisation at a fixed non-characterising
smooth slope varies among the representatives of a Legendrian non-simple
knot type.

\begin{example}\label{ex:fixed}
Consider contact \((+1)\)-surgery on \(L_{3,0}\) and \(L_{2,1}\).
Both have Thurston--Bennequin invariant \(-2\), so both surgeries
have smooth coefficient \(-1\). By Corollary~\ref{thm:pure}, the
first surgery determines \(L_{3,0}\). The second gives the same
contact manifold as contact \((+1)\)-surgery on \(S_+(L_2)\)
by Theorem~\ref{thm:mixed}. Indeed,
all three contact structures are overtwisted by Lemma~\ref{lem:disk}
and, by \eqref{eq:integer}, \(4d_3=5-r^2\). Thus \(d_3=-1\) for
the first surgery and \(d_3=1\) for the other two.

Similarly, in Figure~\ref{fig:slopes}(c) and (e), \(+4\) is
characterising for \(L_{6,0}\) and non-characterising for \(L_{3,3}\).
Both have \(\tb=-5\). By \eqref{eq:mixed} both entries for
\(L_{3,3}\) have \(d_3=-1\).
\end{example}

\Needspace{10\baselineskip}
The same discrepancy occurs for non-integral smooth slopes on other
knot types. For example, taking \(n=9\) in Corollary~\ref{cable}
gives
\[
 \Surg{413425/9}{C_{9,5104}(T_{71,8})}
               \cong \Surg{413425/9}{T_{71,647}} .
\]
The maximal Thurston--Bennequin invariant of the cable is \(45233\),
whereas \(2g(T_{71,647})-1=45219\). Thus \(6328/9\) is characterising
for the maximal representative of the cable. After \(a\) positive
and \(b\) negative stabilisations the corresponding slope
\(6328/9+a+b\) is still characterising whenever \(\min\{a,b\}\leq6\).

\subsection{A characterising smooth slope}
There is a converse question. If a smooth slope determines \(K\),
must the corresponding contact slope determine \(L\)? By
Lemma~\ref{lem:classical}, the only possible obstruction is another
Legendrian representative of \(K\) with the same classical invariants
up to orientation.

\begin{corollary}\label{opposite}
  \ConverseStatement
\end{corollary}
\begin{proof}
The smooth slope is \(1+c\), which in the first case is positive
and in the second is non-integral. Apply Theorems~\ref{thm:BS}
and~\ref{thm:max}.
\end{proof}

\begin{example}
On \(m(6_1)\#m(6_1)\) the three maximal representatives have
\(\tb=-5\). At the same smooth slope \(s=-9/2\), contact
\(1/2\) is non-characterising for all three, whereas contact
\(3/2\) is characterising for their common once-stabilised
representative up to orientation. Indeed, both conclusions follow
from Corollary~\ref{composite}. If instead we keep the contact
coefficient fixed at \(1/2\), it becomes characterising after one
stabilisation, now at smooth slope \(-11/2\).
\end{example}

\Needspace{10\baselineskip}
\subsection{Recognising the smooth knot type}
We can also use the proof of Theorem~\ref{prop:general} to recognise
a smooth knot when a surgery manifold is given. For the remainder
of this section we again take \(K=\K\).

\begin{corollary}\label{cor:smooth}
  \RecognitionStatement
\end{corollary}
\begin{proof}
If \(J\) is isotopic to \(K\), take a maximal or purely stabilised
representative. Otherwise \(\tau(J)=0\) by Theorem~\ref{thm:BS},
so \eqref{eq:bound} gives \(\tb(L')+|r(L')|\leq-1\) for every
representative \(L'\) of \(J\).
\end{proof}

\Needspace{17\baselineskip}
When the classical invariants are given in advance, finding a single
contact manifold common to the two collections suffices.

\begin{proposition}\label{prop:recognise}
Let \(L'\) represent a knot \(J\) in \((S^3,\std)\), with
\(\tb(L')=1-a\) and \(|r(L')|=a\), where \(a\geq0\) is an integer.
Fix \(s\in\Q\) and put \(c=s-1+a\ne0\). Let
\[
 \mathcal L_a=
   \begin{cases}
       \{L_0,L_1\} &\text{if \(a=0\)},\\
       \{L_{a,0}\} &\text{if \(a>0\)} .
   \end{cases}
\]
The following are equivalent.
\begin{enumerate}
\item \(J\) is isotopic to \(K\).
\item \(\C_c(L')\cong\C_c(L)\) for some \(L\in\mathcal L_a\).
\item Some member of \(\C_c(L')\) is contactomorphic to a member
of \(\C_c(L)\) for some \(L\in\mathcal L_a\).
\end{enumerate}
\end{proposition}
\begin{proof}
If \(J\) is isotopic to \(K\), the classification in
Section~\ref{sec:m52} gives \(L'\lh L\) for some
\(L\in\mathcal L_a\). Thus (1) implies (2), and clearly (2)
implies (3). Given (3), forget the contact structures. Since the
Thurston--Bennequin invariants agree, we obtain
\(\Surg{s}{J}\cong\Surg{s}{K}\). Now \(\tb(L')+|r(L')|=1\), so
Corollary~\ref{cor:smooth} gives (1).
\end{proof}

If \(s-1+a=0\), orient \(L'\) so that \(r(L')=a\) and stabilise it
positively. This replaces \(a\) by \(a+1\), giving contact
coefficient \(1\) for the same smooth slope. On the other hand,
if we start with the classical invariants of \(L_{a,b}\), where
\(a,b>0\), then after \(u\) positive and \(v\) negative stabilisations
the sum of the Thurston--Bennequin invariant and the absolute value
of the rotation number is
\[
         1-a-b-u-v+|a-b+u-v|=1-2\min\{a+u,b+v\}\leq-1.
\]
Thus no further stabilisation of this representative has the
invariants required by Corollary~\ref{cor:smooth}. This leaves open
the possibility that another representative of \(J\) has these
invariants.

\subsection{Remaining slopes}
The last column of Table~\ref{tab:slopes} leaves two questions.

\begin{question}\label{q:max}
For which rational \(-1<c<0\) do we have
\(\C_c(L_0)\cong\C_c(L_1)\)?
\end{question}

\begin{question}\label{q:mixed}
For \(a,b\geq1\) and \(n\geq2\), when is \(a+b-1-n\) a
non-characterising contact slope for \(L_{a,b}\), assuming this
coefficient is non-zero?
\end{question}

By Lemma~\ref{lem:classical}, any example of non-characterisation in
Question~\ref{q:mixed} gives a knot distinct from \(K\) with the
same smooth \((-n)\)-surgery. Indeed, a second representative of
\(K\) with the same classical invariants would be Legendrian isotopic
to \(L_{a,b}\).

\clearpage

\appendix
\section{Some linear algebra for contact surgery}\label{app:linear}

In this appendix write \(t=\tb(L)\), \(r_0=r(L)\) and \(s=t+c\).

\subsection{Positive integral contact surgery}\label{app:integer}
Let \(c=N\geq2\) and write \(k=N-1\). By~\cite{DG,DGS}, the diagram in Figure~\ref{fig:integrals}(a) consists of \(L\) and \(k\) parallel copies of a push-off
stabilised with sign \(\epsilon\). Orient the push-offs compatibly
with \(L\). Each links \(L\) algebraically \(t\) times and any
two link \(t-1\) times. Thus, in the handle basis
\(e_0,\ldots,e_k\), with \(e_0\) corresponding to \(L\), we have
\begin{equation}\label{eq:intmatrix}
 Q=\begin{pmatrix}
 t+1&t\one^T\\ t\one&(t-1)\one\one^T-I_k
 \end{pmatrix},
 \qquad
 \rv=\begin{pmatrix}r_0\\(r_0+\epsilon)\one\end{pmatrix}.
\end{equation}
Make the unimodular change of basis
\[
      f_i=e_i-e_0\quad (1\leq i\leq k),\qquad
      g=e_0-\sum_{i=1}^k f_i .
\]
Since \(Q(f_i,f_j)=-\delta_{ij}\) and \(Q(e_0,f_i)=-1\), we have
\(Q(g,f_i)=0\) and \(Q(g,g)=t+1+k=s\). In the basis \(g,f_1,\ldots,f_k\)
the matrix and rotation covector are
\[
           \operatorname{diag}(s,-I_k),\qquad
           (r_0-k\epsilon,\epsilon,\ldots,\epsilon).
\]
If \(s\ne0\), it follows that
\begin{equation}\label{eq:intsquare}
      \rv^TQ^{-1}\rv=\frac{(r_0-k\epsilon)^2}{s}-k,\qquad
      \sig(Q)=\sgn(s)-k .
\end{equation}
Substituting in Equation~\eqref{eq:d3}, with \(\chi(X)=k+2\) and \(\ell=1\),
gives
\[
                  4d_3=\frac{(r_0-k\epsilon)^2}{s}-3\sgn(s)+2 .
\]
When \(s=0\), the cokernel is infinite cyclic, generated by the class
of the first dual basis vector. The Euler class therefore has coefficient
\(r_0-k\epsilon\). For \(N=1\) the matrix is \((t+1)\) and the rotation
covector is \((r_0)\), giving the same formulas with \(k=0\).
This also identifies the Euler class modulo \(|s|\) when \(s\ne0\).

\subsection{Opposite smooth coefficients}\label{app:opposite}
We give the computation from \cite[Section~3.2]{LZ} needed in
the proof of Lemma~\ref{lem:classical}.
Suppose \(c=p/q\) with \(q=1\) or \(2\), and let \(L_0,L_1\)
be the two Legendrian knots. Write \(r_i=r(L_i)\) and assume that
the corresponding smooth coefficients are \(s=D/q\) and \(-s\), where \(D>0\).
We will show that equality of the two multisets of \(d_3\)-invariants
implies that \(6D/q\) is a sum of two integral squares.

For each choice of extension the formula for smooth coefficient \(s\)
takes the form
\begin{equation}\label{eq:form}
             4d_3=\frac{(r_0+\alpha)^2}{s}-3\sgn(s)+\beta .
\end{equation}
The values of \(\alpha,\beta\) in Table~\ref{tab:half} depend on the
contact coefficient and the choice of extension. The same table applies
to the other knot with \(r_0,s\) replaced by \(r_1,-s\).

\begin{table}[htbp]
\centering\small
\begin{tabular}{@{}lcc@{}}
\toprule
Contact coefficient & \(\alpha\) & \(\beta\)\\
\midrule
\(N\), \(N\geq1\) & \(\pm(N-1)\) & \(2\)\\
\(-N\), \(N\geq1\) & \(2i-(N-1)\), \(0\leq i<N\) & \(-2\)\\
\(1/2\) & \(0\) & \(1\)\\
\(-h-1/2\), \(h\geq0\) & \(2i-h\), \(0\leq i\leq h\) & \(-1\)\\
\(h+3/2\), \(h\geq0\) & \(\pm(h+1)\) & \(1\)\\
                       & \(\pm h\) & \(3\)\\
\bottomrule
\end{tabular}
\caption{The constants in Equation~\eqref{eq:form}. All parameters
are integral. An expression \(\pm0\) contributes one entry. The last
two rows refer to the same contact coefficient.}\label{tab:half}
\end{table}

Put \(t=\tb(L_0)\). The first row follows from \eqref{eq:integer}.
For the others use \cite{DG,DGS}. In row two a push-off stabilised
\(N-1\) times, \(i\) of them positively, gives the matrix \((s)\)
and rotation number \(r_0+2i-(N-1)\).

\begin{figure}[htbp]
\centering
\begin{tikzpicture}[font=\small,line cap=round]
\begin{scope}[xshift=-3.38cm]
 \frontwindow{2.38}
 \begin{scope}[yshift=1.99cm]\frontflat\end{scope}
 \begin{scope}[yshift=1.80cm]\frontflat\end{scope}
 \node[right] at (2.08,1.90) {\(+1\)};
 \node at (0,1.27) {\(c=1/2\)};
 \foreach \z in {-.06,.06}{
 \begin{scope}[yshift=\z cm]\twostages{1}{-1}\end{scope}}
 \node[right] at (2.08,0) {\(-1\)};
 \node at (0,-1.04) {\(c=-5/2\)};
\end{scope}
\begin{scope}[xshift=3.28cm]
 \frontwindow{2.38}
 \begin{scope}[yshift=2.17cm]\frontflat\end{scope}
 \node[right] at (2.08,2.17) {\(+1\)};
 \foreach \z in {1.22,1.34}{
  \begin{scope}[yshift=\z cm]
  \frontstart
  \begin{scope}[xshift=-.825cm,xscale=.5]\zig{1}\end{scope}
  \draw[semithick] (0,0)--(2.08,0);\end{scope}}
 \node[right] at (2.08,1.28) {\(-1\)};
 \begin{scope}[yshift=1.10cm]
 \frontstart
 \begin{scope}[xshift=-.825cm,xscale=.5]\zig{1}\end{scope}
 \draw[semithick] (0,0)..controls (.09,0) and (.19,-1.18)..(.28,-1.18);
 \begin{scope}[xshift=1.00cm,yshift=-1.18cm,xscale=.436364]\zig{-1}\end{scope}
 \draw[semithick] (1.72,-1.18)--(2.08,-1.18);
 \end{scope}
 \node[right] at (2.08,-.08) {\(-1\)};
 \node at (0,-1.04) {\(c=7/2\)};
\end{scope}
\end{tikzpicture}
\caption{Local surgery diagrams for Table~\ref{tab:half}. On the
left the two parallel components have the indicated coefficient
on each. On the right \(h=2\). The three negative components share
the first stabilisation, and the last carries a further stabilisation
of the opposite sign. Outside the front windows the curves follow the
original knot and its push-offs.}\label{fig:half}
\end{figure}
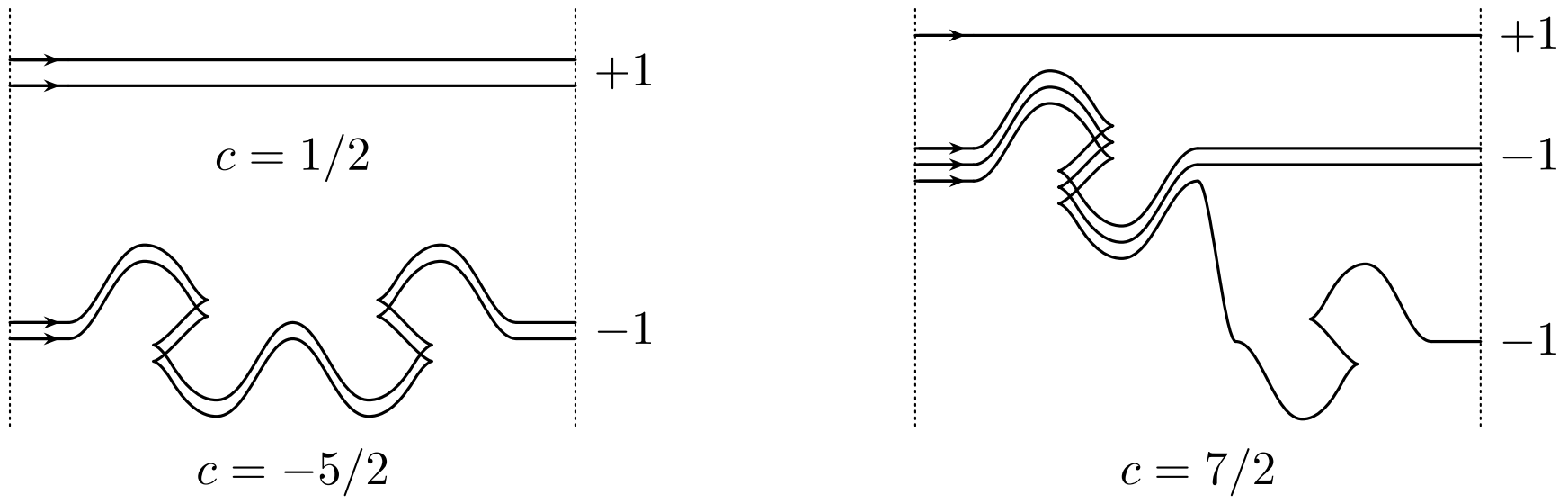

For rows three and four see Figure~\ref{fig:half}. The two positive
surgeries for \(c=1/2\) give \(Q=t\one\one^T+I_2\) and
\(\rv=r_0\one\). For \(c=-h-1/2\), Legendrian surgery on two
parallel copies of an \(h\)-fold stabilisation gives
\(Q=(t-h)\one\one^T-I_2\) and \(\rv=(r_0+2i-h)\one\).
In either case \(Q\one=2s\one\). The other eigenvalue is \(+1\) in row three
and \(-1\) in row four. Now use \eqref{eq:d3}.

For \(c=h+3/2\) use the diagram of \cite{DG,DGS} with a
positive surgery on \(L_0\). When \(h>0\) the negative part consists of \(h\) parallel copies of
a once stabilised push-off and one further push-off stabilised once
more. Write \(\epsilon,\nu\) for the two signs. When \(h=0\) there
is just one twice stabilised push-off, and only the sum
\(\epsilon+\nu\) matters. Let \(e_0\) denote the positive handle,
\(e_1,\ldots,e_h\) the first \(h\) negative handles, and \(e_*\)
the last handle. As in Equation~\eqref{eq:intmatrix}, subtract \(e_0\)
from each negative handle to obtain \(f_1,\ldots,f_h,f_*\). The attaching
circle of the last handle links each of the first \(h\) negative
components \(t-1\) times and has smooth framing \(t-3\). Thus
\[
 \begin{aligned}
   Q(f_i,f_j)&=-\delta_{ij},& Q(f_*,f_i)&=0,& Q(f_*,f_*)&=-2,\\
   Q(e_0,f_i)&=-1,& Q(e_0,f_*)&=-1,& Q(e_0,e_0)&=t+1 .
 \end{aligned}
\]
Over \(\Q\), replace \(e_0\) by \(g=e_0-\sum_{i=1}^h f_i-f_*/2\).
In the new basis the matrix and rotation covector are
\[
          \operatorname{diag}(s,-I_h,-2),\qquad
  \left(r_0-h\epsilon-\frac{\epsilon+\nu}{2},
            \underbrace{\epsilon,\ldots,\epsilon}_{h},\epsilon+\nu\right).
\]
Substitution into Equation~\eqref{eq:d3} gives
\[
       \alpha=-h\epsilon-\frac{\epsilon+\nu}{2},\qquad
       \beta=3-\frac{(\epsilon+\nu)^2}{2}.
\]
The last two rows correspond to equal and opposite signs, respectively.

Suppose now that the \(d_3\)-invariants agree, with multiplicities.
If there is a pair of corresponding entries with the same \(\beta\),
then Equation~\eqref{eq:form} gives
\[
                (r_0+\alpha)^2+(r_1+\alpha')^2=6D/q ,
\]
as desired. If no such pair exists, then \(c=h+3/2\) and the
bijection must exchange the \(\beta=1\) and \(\beta=3\) groups.
This is impossible for \(h=0\) since the two groups have different
cardinalities. For \(h>0\), pair the two entries with \(\beta=1\)
on the first side with the two entries with \(\beta=3\) on the
second. Adding the two equalities and dividing by two gives
\[
                  r_0^2+r_1^2+(h+1)^2+h^2=8s .
\]
Applying the same argument to the other two pairs gives the same left hand side equal to \(4s\), a contradiction since \(s>0\).

\end{document}